\documentclass{amsart}

\usepackage[OT2, T1]{fontenc}
\usepackage{url}
\usepackage{amsmath}
\usepackage{array}
\usepackage{graphicx}
\usepackage{amsfonts}
\usepackage{amssymb}
\usepackage{amstext}
\usepackage{amsthm}
\usepackage{mathrsfs}
\usepackage{colonequals}
\usepackage{enumitem}
\usepackage[all,cmtip]{xy}
\usepackage{fullpage}
\usepackage{mathtools}
\usepackage{bm}
\usepackage[alphabetic,lite]{amsrefs}
\usepackage{hyperref}
\usepackage{cleveref}
\usepackage{tikz-cd}

\usepackage{xcolor}

\numberwithin{equation}{subsection}

\newtheorem{theorem}{Theorem}
\numberwithin{theorem}{section}
\newtheorem{lemma}[theorem]{Lemma}
\newtheorem{proposition}[theorem]{Proposition}
\newtheorem{corollary}[theorem]{Corollary}

\theoremstyle{definition}

\theoremstyle{remark}
\newtheorem{rem}[theorem]{Remark}

\newtheorem{example}[theorem]{Example}

\newcommand{\bA}{\mathbb{A}}
\newcommand{\bC}{\mathbb{C}}

\newcommand{\bG}{\mathbb{G}}

\newcommand{\bQ}{\mathbb{Q}}
\newcommand{\bR}{\mathbb{R}}

\newcommand{\bZ}{\mathbb{Z}}

\newcommand{\cA}{\mathcal{A}}

\newcommand{\cF}{\mathcal{F}}

\newcommand{\cH}{\mathcal{H}}

\newcommand{\cO}{\mathcal{O}}

\newcommand{\cX}{\mathcal{X}}

\newcommand{\fm}{\mathfrak{m}}
\newcommand{\fp}{\mathfrak{p}}
\newcommand{\fq}{\mathfrak{q}}

\newcommand{\cris}{_{\mathrm{cris}}}

\DeclareMathOperator{\GL}{GL}

\DeclareMathOperator{\PGL}{PGL}

\DeclareMathOperator{\GSp}{GSp}

\DeclareMathOperator{\SO}{SO}
\DeclareMathOperator{\GSpin}{GSpin}

\DeclareMathOperator{\Tr}{Tr}
\DeclareMathOperator{\Nm}{Nm}
\DeclareMathOperator{\Trd}{Trd}
\DeclareMathOperator{\trd}{trd}
\DeclareMathOperator{\nrd}{nrd}

\DeclareMathOperator{\disc}{disc}
\DeclareMathOperator{\Gal}{Gal}
\DeclareMathOperator{\End}{End}

\DeclareMathOperator{\Aut}{Aut}

\DeclareMathOperator{\Res}{Res}
\DeclareMathOperator{\Spec}{Spec}

\DeclareMathOperator{\ad}{ad}

\DeclareMathOperator{\Fil}{Fil}

\DeclareMathOperator{\Cl}{Cl}
\DeclareMathOperator{\Pic}{Pic}
\DeclareMathOperator{\Cor}{Cor}

\DeclareMathOperator{\inv}{inv}
\DeclareMathOperator{\Sh}{Sh}

\begin{document}

\title[]{Infinitely many supersingular primes for abelian varieties parametrized by Shimura curves}

\author {Fangu Chen}

\begin{abstract}
    We extend our earlier generalization of Elkies’ theorem on the infinitude of supersingular primes for certain Kuga–Satake abelian varieties by removing the genus-zero assumption on the underlying Shimura curve. The key idea is to use Hecke correspondences to construct a rational function whose zeros and poles all lie in the Hecke orbit of a given non-CM point, and to study the intersections of its divisor with CM cycles. We use our earlier results on the reduction of CM cycles at finite places and refine our analysis of real CM points to remove certain class number assumptions.
\end{abstract}

\maketitle

\section{Introduction}

Elkies \cites{MR903384, MR1030140} proved that an elliptic curve over a number field with a real embedding has infinitely many primes of supersingular reduction. 
In \cite{chen2025infinitelysupersingularprimesmumfords}, we obtained an analogue of Elkies’ theorem for certain Kuga–Satake abelian varieties, and in particular, for certain abelian fourfolds of Mumford type, under the assumption that the underlying Shimura curve is isomorphic to $\mathbb{P}^1$. A coordinate for a genus-zero Shimura curve is also used in \cites{MR2705896, MR2414789} on superspecial reductions for abelian surfaces with quaternionic multiplication
and in \cite{LMPT} on basic reductions for some abelian fourfolds with an action of $\mu_5$.

%\subsection{The main result}

The main theorem in this paper extends \cite{chen2025infinitelysupersingularprimesmumfords}*{Theorem~1.1}
by removing the assumption that the Shimura curve is isomorphic to $\mathbb P^1_F$ and allowing the auxiliary quadratic fields used to describe its real CM points to have nontrivial class groups. 

Let $F\neq\mathbb Q$ be a totally real number field with narrow class number $1$. Let $B$ be a quaternion algebra over $F$ split at exactly one real place. The trace-zero subspace $B^0$, equipped with the quadratic form $\Tr_{F/\mathbb Q}\circ\nrd$, gives rise to a Shimura curve of Hodge type parametrizing Kuga--Satake abelian varieties. At the levels of \S\ref{sec:ShimuraDatum}, the adjoint quotient $G\to G_0=\operatorname{Res}_{F/\mathbb Q}\operatorname{PGL}_{1,B}$ induces a morphism $ \Sh_K(G,X)\to \Sh_{K_0}(G_0,X)$.
Under the finite-place hypothesis below, the target identifies with $\Sh/F$, the canonical model of $\cO^1\backslash\cH$, where $\cO^1$ is the norm-one group of a maximal order of $B$.

\begin{theorem}\label{thm:main}
Assume that $2$ is inert in $F$ and that $B$ is split at every finite place of $F$. Let $A$ be an abelian variety over a number field,  parametrized by the Hodge type Shimura datum $(G,X)$ giving rise to a closed point $P$ on  $\operatorname{Sh}$ under the natural morphism $\Sh_{K}(G,X) \to \Sh_{K_0}(G_0, X) \simeq \Sh$ (see \S\ref{sec:ShimuraDatum}). If $P$ is not CM, assume that for at least one real embedding $\rho: F\xhookrightarrow{}\mathbb{R}$, the set of real geometric points of $P$ is not invariant under the involution on $\Sh_{\rho}(\mathbb{R})$ induced by the Hecke operator $T_{\fp_2}$ (see \Cref{lem:realHeckeram}). Then $A$ has supersingular reduction at infinitely many primes of its field of definition. 
\end{theorem}

\begin{rem}
    When $F=\mathbb Q$, the assumptions on $B$ give  $B\simeq M_2(\mathbb Q)$ and $\Sh\simeq Y(1)$. Consequently, the abelian variety $A$ in the theorem is geometrically isogenous to $E^4$, where $E$ is an elliptic curve. When $E$ is defined over a real number field, Elkies' theorem \cite{MR1030140} gives infinitely many primes of supersingular reduction for $E$, and hence for $A$.
\end{rem}
\begin{rem}
    For a non-CM closed point $P$, this hypothesis on real geometric points of $P$ is equivalent to requiring that the residue field $\kappa(P)$ admit a real embedding and that $P\notin\operatorname{Supp}(T_{\fp_2}(P))$. In particular, the hypothesis holds whenever $[\kappa(P):F]$ is odd. %Indeed, above each real embedding of $F$ there are then an odd number of real points of $P$, and the dyadic involution acts without fixed points on the non-CM locus.
\end{rem}

Although \Cref{thm:main} is stated in terms of certain Kuga–Satake abelian varieties, it admits an intrinsic formulation on the underlying quaternionic Shimura curve. This perspective leads to results on basic reduction for related unitary PEL families and supersingular reduction for certain K3 surfaces, as explained in \S\ref{sec:otherfamilies}.

\subsection{Heuristics}

When $A$ is non-CM, the infinite set of primes in \Cref{thm:main} has density zero by \cite{hui2025distributionsupersingularprimesabelian}. 
For a non-CM elliptic curve $E/\mathbb Q$, Lang and Trotter \cite{MR568299} proposed a probabilistic model compatible with the Sato-Tate distribution and congruence conditions from the Galois representations on $E_{\mathrm{tors}}$. In their model, the Frobenius trace $a_p(E)$ vanishes with probability approximately $C_E / (2\sqrt{p})$, for an explicit constant $C_E>0$, 
leading to the conjecture that the number of supersingular primes up to $x$ grows asymptotically like \[\sum_{p\leq x} \frac{C_E}{2\sqrt{p}} \sim C_E\frac{\sqrt{x}}{\log x}\]  as $x\to \infty$.

For abelian varieties of dimension $g$, consider the Siegel moduli space $\mathcal A_g$ of dimension $d=g(g+1)/2$. The number of Frobenius characteristic polynomials of $g$-dimensional abelian varieties over $\mathbb{F}_q$ for $q = p^f$ is $\asymp_g q^{d/2}$ by \cite{MR1657992}*{Theorem~1.1}, and the number of those with a fixed Newton polygon $b$ of $\cA_g$ is $O_g(q^{d_b/ 2})$, where $d_b$ is the dimension of a central leaf associated to $b$ by \cite{MR3841493}*{Lemma~2.2}. 
Fix an abelian variety $A$ over a number field with Mumford-Tate group $\GSp_{2g}$. In the spirit of Lang-Trotter, one might take $q^{-(d-d_b)/2}$ as a first approximation to the order of magnitude of the probability that $A$ reduces into the Newton stratum indexed by $b$ at a prime of good reduction of norm $q$.
More generally, for a $d$-dimensional Shimura variety of abelian type, the Newton polygon of the Frobenius characteristic polynomial admits a group-theoretic analogue in terms of the Newton point $\nu_b$ (see for instance \cite{MR2252119}*{\S1.5}). Together with the dimension formulas for Newton strata and central leaves \cite{MR4557079}*{\S2, \S4}, we expect a similar heuristic probability. 
Writing $c_b$ for the codimension of the Newton stratum indexed by $b$, we have $\frac{c_b}{2} \leq \frac{d-d_b}{2} \leq c_b$.
Since $\sum_{\mathfrak p}(N\mathfrak p)^{-\alpha}$ converges precisely when \(\alpha > 1\), summing the heuristic probabilities over primes yields a series that diverges in codimension one and converges in codimension at least three; the case of codimension two  appears more subtle. In all cases, a more precise heuristic would require a finer understanding of the distribution of Frobenius conjugacy classes. Even at this coarse level, however, these considerations lead us to ask whether, for a Hodge-generic point, the primes of non-\(\mu\)-ordinary reduction form an infinite set of density zero, whereas reduction into Newton strata of codimension at least three occurs only finitely often.

For the Shimura curve considered here, the non-$\mu$-ordinary locus coincides with the basic locus which has $d_b=0$ and corresponds to supersingular reduction of the associated Kuga--Satake abelian varieties. Accordingly, the heuristic yields a prediction comparable to the classical elliptic curve case. In \S\ref{sec:lowerbd}, assuming GRH for Hecke \(L\)-functions, we obtain a quantitative refinement of \Cref{thm:main} that establishes a lower bound of order $\log\log x$.

\subsection{Strategy of the proof}

Our proof builds on the idea of Elkies. His proof evaluates the class polynomial $P_D$ associated with the imaginary quadratic order of discriminant $-D$ at the $j$-invariant of the given elliptic curve $E$ to detect primes at which $E$ has the same reduction as one of the CM elliptic curves. An alternative perspective on Elkies' proof is to consider the rational function $j-j(E)$, whose divisor on $X(1)$ is the point represented by $E$ minus the cusp, and evaluate it on the varying CM cycles.  

In our setting, we use Hecke correspondences to construct a rational function $f$ whose zeros and poles all lie in the Hecke orbit of the closed non-CM point $P$ given by the fixed abelian variety, and then evaluate $f$ on two CM cycles for the same quadratic extension $F(\sqrt{-\lambda})$. This gives an element of $F^\times$ whose valuations record intersections. Given any finite set $S$ of primes, the goal is to choose $\lambda$ so that such an intersection occurs at a prime $\fp\notin S$ that is inert or ramified in $F(\sqrt{-\lambda})$. At such a prime, the abelian varieties parametrized by the CM cycles have supersingular reduction, and hence so does the given abelian variety by isogeny invariance. To this end, we combine a pairing of CM lifts at the ramified prime $(\lambda)$ with a sign analysis at the real places and apply Hilbert reciprocity.

\subsubsection{A principal divisor supported on Hecke orbits}

We use Hecke operators first to produce a divisor of degree zero and then to annihilate its class in the Jacobian. Indeed, let $\mathfrak{l}$ be a prime at which $B$ is split, and $T_{\mathfrak{l}}$ be the Hecke correspondence of degree $d_{\mathfrak{l}} =\mathrm N\mathfrak l+1$. Then \[D=\chi_{\mathfrak l}(T_{\mathfrak l})(T_{\mathfrak l}-d_{\mathfrak l})P\] is principal, where $\chi_{\mathfrak l}$ is the monic minimal polynomial of $T_{\mathfrak l}$ on the Jacobian.
In the genus-zero case one takes $\chi_{\mathfrak l}=1$. Write $D = \operatorname{div}(f)$. Since $P$ is non-CM, the Bruhat--Tits tree description of the $T_{\mathfrak l}$-Hecke orbits of its geometric points shows that some point occurs in $D$ with coefficient one. Thus $f$ has a simple zero.
For the analysis at the real places, we choose $\mathfrak l\nmid 2$ to split in each of the fields $F(\sqrt{-\epsilon_i})$, where $\epsilon_i$ is a unit negative at $\rho_i: F\xhookrightarrow{}\bR$ and positive at every other real place.

Earlier works regarding compact genus-zero Shimura curves chose an elliptic point with an automorphism of even order as an auxiliary comparison point. One had to rule out the possibility that the CM cycle met only this auxiliary point at the produced supersingular prime. Here every zero and pole of $f$ lies in the Hecke orbit of $P$. Thus, at a prime where the CM abelian varieties have supersingular reduction, an intersection with either a zero or a pole gives the desired conclusion by isogeny invariance.

\subsubsection{The CM cycles and their intersection with the principal divisor}

For a suitable totally positive prime $\lambda$ of $F$, consider the CM cycles $Z(\lambda)$ and $Z(4\lambda)$ attached to the maximal order of $F(\sqrt{-\lambda})$ and its suborder of conductor $2$. Let $Z=Z(\lambda)+Z(4\lambda)$. Since $P$ is non-CM, $D$ and $Z$ have disjoint support in characteristic zero. Scale  $f$  so that its divisor on the integral model is the closure $\overline D$. The intersection formula gives
\[
                v_{\mathfrak p}(f(Z))
                 =(\overline D,\overline Z)_{\mathfrak p}.
\]
In particular, a nonzero valuation detects a CM point meeting a zero or a pole of $f$ in the special fiber.
When $\lambda$ lies above a sufficiently large rational prime that splits completely in $F$, the pairing of CM lifts \cite{chen2025infinitelysupersingularprimesmumfords}*{Propositions~4.6 and~4.8} shows that each geometric point in the specialization of $Z$ at $(\lambda)$ occurs with even multiplicity, which implies $f(Z)$ is a square modulo $\lambda$ if the specializations of $\operatorname{Supp}(D)$ and $\operatorname{Supp}(Z)$ at $(\lambda)$ are disjoint.

\subsubsection{Signs at the real places}

Under the assumption that $2$ is inert in $F$ and congruence condition of $\lambda$, at a real place $\rho:F\xhookrightarrow{}\bR$, each of the two CM cycles has a unique real point, and the  involution $R_\rho$ on $\Sh_{\rho}(\bR)$ induced by the dyadic Hecke operator $T_{\fp_2}$ exchanges them. Since nonreal CM points come in conjugate pairs, the sign of $\rho(f(Z))$ is the sign of $f_\rho(x)f_\rho(R_\rho x)$, where $x$ is either real CM point.

The hypothesis on $P$ gives a real place $\rho$ at which $R_\rho$ does not preserve the set of real geometric points of $P$. The construction of the principal divisor $D$ preserves this asymmetry: by our choice of  $\mathfrak l$, the operator defining $D$ commutes with $R_\rho$ and acts injectively on real non-CM divisors modulo two. This follows from the description of the vertices fixed by complex conjugation in the $T_{\mathfrak l}$-Hecke orbit of a real non-CM point as a bi-infinite line.
Consequently, $R_\rho$ does not preserve the set of real zeros and poles of $f_\rho$ of odd order. As $x$ crosses a point where exactly one of $x$ and $R_\rho x$ belongs to this set, the product $f_\rho(x)f_\rho(R_\rho x)$ changes sign, which gives open arcs on which the displayed product has either sign.

It remains to place the CM points in prescribed arcs. 
For each real embedding $\rho_i$ of $F$, the real locus $\Sh_{\rho_i}(\mathbb R)$ is a union of images of geodesics in the upper half-plane. The ideal class of a prime of $F(\sqrt{-\epsilon_i})$ above $(\lambda)$, taken up to inversion, determines which geodesic image contains the two real CM points. On a real geodesic, their positions are described using the solutions to a norm equation $\Nm_{F(\sqrt{-\epsilon_i})/F}(b)=\lambda$ in $F(\sqrt{-\epsilon_i})$. 
We prescribe the ray class of a prime ideal of $F$ so that it admits a totally positive generator $\lambda$ satisfying the required congruences, and the ideal classes of primes above it in the fields $F(\sqrt{-\epsilon_i})$ to select the geodesic images containing the real CM points. With these classes fixed, the equidistribution theorem for our Hecke character allows us to realize the prescribed signs with a single $\lambda$.

\subsubsection{A new supersingular prime}

Fix any finite set $S$ of residue characteristics to be excluded. In the preceding choice of $\lambda$ we can require that every prime of $F$ above $S$ splits in $F(\sqrt{-\lambda})$. 
If $Z$ meets a zero or pole of $f$ modulo $(\lambda)$, then $(\lambda)$ itself is desired. Otherwise, the pairing of CM lifts implies that $f(Z)$ is a unit with square residue
at $(\lambda)$. Since the product of the real signs is negative,
Hilbert reciprocity applied to $(-\lambda,f(Z))$ gives a prime
$\mathfrak p$ inert in $F(\sqrt{-\lambda})$ at which $f(Z)$ has odd valuation.
In either case, a CM point meets a zero or pole of $f$ at a prime where the CM abelian variety has supersingular reduction. 

\subsection{Organization of the paper}

In \S2, we recall the Shimura curves, the CM cycles, and the results on their reduction from \cite{chen2025infinitelysupersingularprimesmumfords}. We also record the formula relating the valuations of $f(Z)$ to local intersection numbers.
In \S3, we construct the principal divisor using Hecke correspondences.
In \S4, we describe the real CM points on the images of geodesics and establish the equidistribution result needed to control the signs at the real places. In \S5, we apply quadratic reciprocity to complete the proof of the main theorem. In \S6, we give a quantitative refinement of the main theorem by establishing a lower bound for the number of supersingular primes under GRH. In \S7, we give applications to basic reduction in related unitary PEL families and to supersingular reduction of K3 surfaces.

\subsection{Notation}
Let $F\neq \bQ$ be a totally real number field with narrow class number $1$. Equivalently, $F$ is a totally real number field with class number $1$ and units of independent signs.  

Let $B$ be a quaternion algebra over $F$ split at exactly one of the real places of $F$. Denote by $\rho:F\xhookrightarrow{}\bR$ the real place where $B$ is split. 
Let $\mathcal{O} = \mathcal{O}_B$ be a maximal order of $B$ and $\cO^1 \subset\cO$ be the norm-one group. Let $\Sh/F$ be the canonical model of $\cO^1\backslash\cH$.

\subsection*{Acknowledgments}
I thank Josh Lam for suggesting the use of Hecke operators to construct a rational function whose zeros and poles lie in the Hecke orbit of the given point. I also thank Robin Huang for helpful comments on an earlier draft of this paper. I am grateful to Max Planck Institute for Mathematics in Bonn for its hospitality and financial support.

\subsection*{Use of LLMs}
I made extensive use of large language models in searching the literature, discussing and checking mathematical arguments, and drafting and revising the exposition. In particular, ChatGPT identified an error in the treatment of the non-Galois case in an earlier version of the equidistribution argument in \S\ref{sec:equidis} and suggested a correction. I take full responsibility for the mathematical contents of this paper.

\section{Preliminaries}
We briefly recall the setup and relevant results from \cite{chen2025infinitelysupersingularprimesmumfords}.
\subsection{The Shimura curves} \label{sec:ShimuraDatum}
Let $\widetilde{G} = \Res_{F/\bQ}\GL_{1,B}$ be the algebraic group over $\bQ$ with $\widetilde{G}(\bQ) = B^\times$, and $\widetilde{K} = \widehat{\mathcal{O}}^\times = \prod \mathcal{O}_v^\times \subset \widetilde{G}(\bA_f)$. Strong approximation and $h_+(F) = 1$ imply that $\widetilde{G}(\bQ)\backslash \mathcal{H}^{\pm} \times \widetilde{G}(\bA_f) / \widetilde{K}  = \widetilde{\Gamma} \backslash \mathcal{H} = \cO^1 \backslash \mathcal{H}$, where $\widetilde{\Gamma} = \{\alpha \in \mathcal{O}^\times : \nrd(\alpha) \in \mathcal{O}_F^\times \text{ is totally positive}\}$.
The reflex field of this Shimura curve is $\rho(F)$. Let $\Sh$ be the canonical model of the Shimura curve. 

Let $V = B^0= \{\alpha \in B: \trd(\alpha) = 0\}$, then $(V, Q_F:=\nrd|_{B^0})$ is a $3$-dimensional quadratic space over $F$. Let $(V, Q := \Tr_{F/\bQ}\circ Q_F)$ be the $(3[F:\bQ])$-dimensional quadratic space over $\bQ$. The signature of $(V, Q)$ is $(3[F:\bQ]-2,2)$. Let $\mathcal{D} = \{w\in V\otimes_{\bQ} \bC: [w,w]_Q = 0, [w,\bar{w}]_Q <0 \} / \bC^\times$ be the space of oriented negative definite $2$-planes in $V_{\bR}$ and \begin{equation} \label{eq:Hermitian_domain}
    X = \{w\in V\otimes_{F, \rho} \bC: [w,w]_Q = 0, [w,\bar{w}]_Q <0 \} / \bC^\times\simeq\mathcal{H}^\pm.
\end{equation} For a Hodge structure $V$ defined by  $[w] \in X$, we have $F \subseteq \End_{Hdg}(V)$. 

Let $C(V)$ be the Clifford algebra of $V$ over $\bQ$. It has a $\bZ/2\bZ$-grading $C(V) = C^+(V) \oplus C^-(V)$, where $C^+(V)$ is the even Clifford algebra. The reductive group scheme $\GSpin(V,Q)$ over $\bQ$ is defined by  \[\GSpin(V,Q)(R) := \{g\in C^+_R(V_R)^\times: g V_R g^{-1} = V_R\}\] for any $\bQ$-algebra $R$, where $C_R$ (resp. $C_R^+$) denotes the Clifford algebra (resp. even Clifford algebra) of a quadratic space over $R$. 
A choice of $\delta \in C(V)^\times$ such that $\delta^* = -\delta$, where $*$ denotes the canonical involution on $C(V)$, defines a symplectic form $\psi_{\delta}: C(V)\times C(V)\to \bQ, \, (x,y)\mapsto \Trd(x\delta y^*)$. The action of $\GSpin(V, Q)$ on $C(V)$ by left multiplication induces an embedding $\GSpin(V, Q) \xhookrightarrow{} \GSp(C(V), \psi_{\delta})$, under which the similitude character on $\GSp(C(V), \psi_{\delta})$ restricts to the spinor norm on $\GSpin(V, Q)$ (\cite{MR3484114}*{1.6, 1.7}).
The action of $\GSpin(V,Q)$ on $V$ by conjugation induces an exact sequence of group schemes over $\bQ$ \begin{equation} \label{eq:GspinSo}
    1 \to \mathbb{G}_m \to \GSpin(V,Q) \to \SO(V,Q) \to 1.
\end{equation} Define $G_0 = \Res_{F/\bQ} \SO(V,Q_F) \subset \SO(V,Q)$ and $G \subset \GSpin(V,Q)$ to be the inverse image of $G_0$ under \eqref{eq:GspinSo}. 

The embedding $(G, X) \xhookrightarrow{}(\GSpin(V, Q), \mathcal{D}) \xhookrightarrow{}(\GSp(C(V),\psi_{\delta}), \mathcal{S}^{\pm})$ realizes $(G,X)$ as a Shimura datum of Hodge type. When $F$ is cubic and $B$ is split at all finite places, we have $\Cor_{F/\bQ}(B) \simeq M_8(\bQ)$ and this Kuga--Satake construction from K3 type Hodge structures with real multiplication is consistent with Mumford's original construction (\cite{MR2492400}*{6.4}). 

Let $L =  V\cap \cO$, and define \begin{align*}
    K &= \{g\in G(\bA_f) : g( C(L\otimes_{\bZ}\widehat{\bZ})) = C(L\otimes_{\bZ}\widehat{\bZ})\}=G(\bA_f)\cap C(L\otimes_{\bZ}\widehat{\bZ})^\times,\\
    K_0 &=\{g\in G_0(\bA_f): g(L\otimes_{\bZ}\widehat{\bZ}) = L\otimes_{\bZ}\widehat{\bZ}\}.
\end{align*}  
There are well-defined maps \begin{equation}\label{eq:morSV1}
    \widetilde{G}(\bQ)\backslash\cH^{\pm}\times \widetilde{G}(\bA_f)/\widetilde{K} \to G_0(\bQ)\backslash X \times G_0(\bA_f)/K_0
\end{equation} and \begin{equation}\label{eq:morSV2}
    G(\bQ)\backslash X\times G(\bA_f)/K \to G_0(\bQ)\backslash X \times G_0(\bA_f)/K_0.
\end{equation} Let $\Gamma_0 := G_0(\bQ)_{+} \cap K_0 \subset F^\times \cO^\times/F^\times$. When $B$ is split at all finite places, \eqref{eq:morSV1} is an isomorphism \begin{equation} \label{eq:connmorSV1}\widetilde{\Gamma}\backslash \cH \xrightarrow{\simeq} \Gamma_0\backslash X^+.
\end{equation} 
For each $g\in G(\bA_f)$, let $\Gamma_g := G(\bQ)_+\cap gKg^{-1}$, then for each connected component $\Gamma_g\backslash X^+ \xhookrightarrow{} G(\bQ)_+\backslash X^+\times G(\bA_f)/K$, \eqref{eq:morSV2} gives a finite map \begin{equation}\label{eq:connmorSV2}
    \Gamma_g\backslash X^+ \to \Gamma_0 \backslash X^+ .
\end{equation}
If $x_1, x_2\in G(\bQ)\backslash X\times G(\bA_f)/K$ map to the same point under \eqref{eq:morSV2}, 
then the corresponding abelian varieties $\cA_{x_1}, \cA_{x_2}$ are isogenous.

\subsection{CM cycles} \label{sec:constructCM}

Let $L = F(\sqrt{-\lambda})$ be a CM extension of $F$ and suppose $\phi: L\xhookrightarrow{} B$ is an embedding with $\phi(\sqrt{-\lambda}) \in \cO$.
Note that $\phi$ defines an optimal embedding $\phi^{-1}(\cO)\xhookrightarrow{}\cO$. 
Let $\widetilde{T} = \Res_{L/\bQ}\bG_m$ and $\tilde{h}: \Res_{\bC/\bR} \bG_m \to \widetilde{G}_\bR$ be the homomorphism defined by \begin{equation} \label{eq:CMcyclecocharacter}
    \bC^\times \to \prod_{\sigma:F\xhookrightarrow{}\bR} \bC^\times = \prod_{\sigma:F\xhookrightarrow{}\bR} (L\otimes_{F, \sigma}\bR)^\times  = (L\otimes_{\bQ}\bR)^{\times}\xhookrightarrow{\phi}(B\otimes_{\bQ}\bR)^\times, 
\end{equation} where $ \bC^\times \to \prod_{\sigma:F\xhookrightarrow{}\bR} \bC^\times$ is the inclusion on the coordinate corresponding to $\rho: F\xhookrightarrow{}\bR$ at which $B$ is split. Consider the CM cycle \begin{equation}\label{eq:CMcycle}\widetilde{T}(\bQ) \backslash \{\tilde{h}\} \times\widetilde{T}(\bA_f) / K_{\widetilde{T}} \xhookrightarrow{}\widetilde{G}(\bQ) \backslash \mathcal{H}^\pm \times\widetilde{G}(\bA_f) / \widetilde{K},\end{equation} where $K_{\widetilde{T}} = \widetilde{T}(\bA_f) \cap \phi^{-1}(\mathcal{\widehat{O}}^\times)$. 

\begin{lemma}[\cite{chen2025infinitelysupersingularprimesmumfords}*{Lemma~3.1}] \label{lem:optemb} 
    Let $
    \widehat{\mathcal{E}} := \{\widehat{\beta}\in \widehat{B}^\times: \widehat{\beta}^{-1} \widehat{\phi(L)}\widehat{\beta} \cap \widehat{\mathcal{O}} = \widehat{\beta}^{-1} \widehat{\phi(\phi^{-1}(\mathcal{O}))}\widehat{\beta}\}$.
    \begin{enumerate}
        \item When $\widehat{B}^\times = B^\times \widehat{\mathcal{O}}^\times$, the set of CM points $\{[\tilde{h}, e]: e\in \widehat{\mathcal{E}}\}$ corresponds to $\cO^\times$-conjugacy classes of optimal embeddings $\phi^{-1}(\mathcal{O})\xhookrightarrow{}\mathcal{O}$.  
        \item When $B$ is split at all finite primes of $F$, the set of CM points $\{[\tilde{h}, e]: e\in \widehat{\mathcal{E}}\}$ is the image of the CM cycle $\widetilde{T}(\bQ) \backslash \{\tilde{h}\} \times\widetilde{T}(\bA_f) / K_{\widetilde{T}}$, which has cardinality $h(\phi^{-1}(\mathcal{O}))$.
    \end{enumerate}
\end{lemma}

\begin{lemma}[\cite{chen2025infinitelysupersingularprimesmumfords}*{Lemma~3.2}]\label{lem:realCMpt}
    When $B$ is split at all finite primes of $F$, complex conjugation defines an involution on the CM cycle $\widetilde{T}(\bQ) \backslash \{\tilde{h}\} \times\widetilde{T}(\bA_f) / K_{\widetilde{T}}$. In particular, if $h(\phi^{-1}(\mathcal{O}))$ is odd, then there is a real point on this CM cycle. 
\end{lemma}

\begin{lemma}[\cite{chen2025infinitelysupersingularprimesmumfords}*{Lemma~3.3}] \label{lem:uniquereal}
    Suppose $F$ is a totally real number field with narrow class number $1$ and $B$ is a quaternion algebra over $F$ unramified at all finite places and exactly one of the real places of $F$. If $\phi: L\xhookrightarrow{}B$ is an embedding with $h(\phi^{-1}(\cO))$ odd, then there is a unique real point on the CM cycle  $\widetilde{T}(\bQ) \backslash \{\tilde{h}\} \times\widetilde{T}(\bA_f) / K_{\widetilde{T}}$ defined by $\phi$.   
\end{lemma}

    When $F$ has a unique prime $\fp$ above $2$, and $\lambda$ is a totally positive prime of $F$ such that $-\lambda$ is a square modulo $4$, we will consider the CM cycles corresponding to the optimal embeddings of the maximal order $\cO_{L}$ and a nonmaximal order $\cO_{F}+\fp\cO_L$. Both orders have odd class numbers, and therefore, each corresponding CM cycle has a unique real point.

    For a CM abelian variety $A$ constructed from $L = F(\sqrt{-\lambda})\xhookrightarrow{} B$, since the Hodge cocharacter factors through $\Res_{L/\bQ}\mathbb{G}_m$, elements of $\Gal(\overline{\bQ}/\bQ)$ that fixes the Hodge cocharacter fixes the CM type. It follows that $L$ contains the reflex field of the CM type, and if a prime $\mathfrak{P}$ of $F$ is inert or ramified in $L$, then $A$ has supersingular reduction at primes above $\mathfrak{P}$.

\subsection{Intersection number} \label{sec:intersection}

Let $R$ be a principal ideal domain with field of fraction $K$. Suppose $\cX / R$ is a smooth proper integral model of a smooth projective geometrically connected curve $X / K$. 

For effective divisors $A,B$ on $\cX$ with no common irreducible components, and a closed point $x_0\in \cX$, the local intersection number $i_{x_0}(A,B)$ of $A$ and $B$ at $x_0$ is the length of the $\mathcal{O}_{\cX, x_0}$-module $\mathcal{O}_{\cX, x_0}/ (\mathcal{O}_{\cX}(-A)_{x_0} + \mathcal{O}_{\cX}(-B)_{x_0})$. For a nonzero prime $\mathfrak p\subset R$, put $k=R/\mathfrak p$ and define
\begin{equation*}
(A,B)_{\mathfrak p}
=\sum_{x\in\cX_k}
[\kappa(x):k]\,i_x(A,B).
\end{equation*} This definition can be extended bilinearly to divisors whose supports have no common irreducible components.

Let $f\in K(X)^\times$ and write $\operatorname{div}_X(f) = D = D_1 - D_2$, where $D_1$ and $D_2$ are effective divisors with disjoint supports. Since $R$ is a PID and $\cX/R$ is smooth, up to replacing $f$ by $cf$ for some $c \in K^\times$, we may assume $\operatorname{div}_{\cX}(f) = \mathcal{D} = \overline{D}_1 - \overline{D}_2$ is horizontal. 

Let $Z = \sum_{z \text{ irreducible}} n_{z} z$ be a divisor on $X$ such that $\operatorname{Supp}(Z) \cap \operatorname{Supp}(D) = \emptyset$, and denote $\mathcal{Z} = \sum_{z} n_{z} \overline z$. Define \begin{equation}\label{eq:number}f(Z) := \prod_{z} \Nm_{\kappa(z)/K} (f(z))^{n_z} \in K^\times.\end{equation}

For every nonzero prime $\fp$ of $R$, we have  \begin{equation}(\mathcal{D}, \mathcal{Z})_{\fp} = v_{\fp}(f(Z)).\end{equation}
\iffalse
\begin{proof}
By additivity, it suffices to take \(Z=z\). Its closure
\(\mathcal{Z}=\operatorname{Spec}B\) is finite flat over \(R\), so \(B\)
is finite free over \(R\), with \(B\otimes_R K=\kappa(z)\).
Write \(f(z)=a/b\), where \(a,b\in B\setminus\{0\}\).

The length definition of intersection multiplicity gives
\[
  i_x\bigl(\operatorname{div}_{\cX}(f),C\bigr)
  =
  \operatorname{length}_{B_x}(B_x/aB_x)
  -
  \operatorname{length}_{B_x}(B_x/bB_x).
\]
A composition series of \(B/aB\), localized at each closed
point \(x\), gives
\[
  \operatorname{length}_R(B/aB)
  =
  \sum_{x\in \mathcal{Z}_k}[\kappa(x):k]\,
  \operatorname{length}_{B_x}(B_x/aB_x),
\]
since each simple factor \(\kappa(x)\) has \(R\)-length
\([\kappa(x):k]\). Moreover, Smith normal form for multiplication
by \(a\) on \(B\) gives
\[
  \operatorname{length}_R(B/aB)
  =v(\det(m_a))
  =v\bigl(\operatorname{Nm}_{\kappa(z)/K}(a)\bigr).
\]
Subtracting the analogous identities for \(b\) proves the result. 
\end{proof}
\fi 
If $\operatorname{Supp}(\mathcal{Z})_{k} \bigcap \operatorname{Supp}(\mathcal{D})_{k} =\emptyset$ where $k = R/\fp$, then $f(Z) \in R_{\fp}^\times$. 

Assume further that $Z$ is an effective divisor. The morphism $\pi:\mathcal{Z} \to \Spec R$ is finite locally free of degree $d$, and there is a canonical norm $\Nm_{\mathcal{Z} /\Spec R}: \pi_* \mathcal{O}_{\mathcal{Z}} \to R$ of degree $d$ compatible with base change.  
Note that the function $f|_Z$ extends uniquely to $\pi^{-1}(U)$ for some open neighborhood $U$ of $\fp$ and $f(Z) = \Nm_{\pi^{-1}(U) /U}(f|_Z)$. Then $f(Z) \equiv \Nm_{\mathcal{Z}_k /k}(f|_{\mathcal{Z}_k}) \in k^\times$.
In particular, if $\mathcal{Z}_k = 2W$ as $k$-rational $0$-cycles, then $f(Z)$ is a square modulo $\fp$. Moreover, suppose $K$ admits a real embedding $\rho_i: K\xhookrightarrow{}\bR$ and  $Z_{\rho_i} = \sum_{[\kappa(x): \mathbb{R}] = 1} n_x x + \sum_{[\kappa(y): \mathbb{R}] = 2} n_y y$, then $\rho_i(f(Z)) = \prod_{[\kappa(x): \mathbb{R}] = 1} f(x)^{n_x} \prod_{[\kappa(y): \mathbb{R}] = 2} \Nm_{\bC/\bR} f(y)^{n_y}$ whose sign depends only on those $f(x)$ with odd $n_x$.

\subsection{Non-Archimedean place} \label{sec:nonarch}
Let $p$ be a sufficiently large rational prime unramified in $F$. Let $k = \mathbb{F}_q \subset \overline{\mathbb{F}}_p$ and $W=W(k)$ be its ring of Witt vectors. Fix an embedding $\iota: \overline{W[p^{-1}]}\xhookrightarrow{}\bC$ and let $\rho': F\xhookrightarrow{} W[p^{-1}]$ such that $\rho = \iota\circ \rho'$. 

Let $K_p = G(\bZ_p)$ and choose some sufficiently small open compact subgroup $K^p\subset G(\bA_f^p)$. Denote by $\Sh_{K_pK^p} = \Sh_{K_pK^p}(G,X)$ the Shimura curve attached to the Shimura datum $(G, X)$ and $\mathscr{S}_{K_pK^p}$ its integral canonical model. The integral model $\mathscr{S}_{K_pK^p}$ is constructed in \cite{MR2669706} as the normalization of the closure of $\Sh_{K_pK^p}$ in the natural integral model of the Siegel modular variety. Let $T$ be an $\mathscr{S}_{K_pK^p}$-scheme, then $x\in \mathscr{S}_{K_pK^p}(T)$ gives a triple $(\cA_x, \lambda_x, \bar{\eta}_x)$, where $(\cA_x, \lambda_x: \cA_x\to \cA_x^\vee)$ is a polarized abelian scheme over $T$ up to isomorphism  and $\bar{\eta}_x$ is a level structure. For a more detailed description in the present setting, see \cite{chen2025infinitelysupersingularprimesmumfords}*{\S2.2}. 
An integral model $\mathscr{S}_{K_0}$ of $\Sh_{K_0}(G_0,X)$ is constructed from  $\mathscr{S}_{K_pK^p}$ by the action of a finite group.

We briefly recall the notion of special endomorphisms following \cite{MR3484114}*{\S 5.1--5.13}; see also \cite{chen2025infinitelysupersingularprimesmumfords}*{\S2.3, \S4.2}.
For a geometric point $x$ of $\mathscr{S}_{K_pK^p}$, let $L(\cA_x)\subset \End(\cA_x)$ denote the lattice of special endomorphisms whose cohomological realizations belong to the distinguished subspaces defined by canonical comparisons with the quadratic space $V$. Put $V(\cA_x):=L(\cA_x)\otimes_{\mathbb Z}\mathbb Q$.

Given an embedding $\phi:F(\sqrt{-\lambda})\hookrightarrow B$, the element $v=\phi(\sqrt{-\lambda})\in V=B^0$ satisfies $Q_F(v)=\lambda$. The corresponding CM Hodge structure is defined by an oriented negative definite plane in $v^\perp$, so that $v$ gives a special endomorphism of the associated Kuga--Satake abelian variety.

Suppose $x\in \mathscr{S}_{K_p K^p}(k)$ such that $\cA_x$ is supersingular, then $V(\cA_x)$ is equipped with an $F$-linear structure and a positive-definite quadratic form $Q'_F$ over $F$. For every finite place $\mathfrak q\nmid p$,
there is an isometry
\begin{equation} \label{eq:quad_comparison}
(V(A_x)\otimes_F F_{\mathfrak q},Q'_F)
\simeq
(V\otimes_F F_{\mathfrak q},Q_F).
\end{equation}
When $p$ is totally split in $F$, the two quadratic spaces over $F_{\fq}$ in \eqref{eq:quad_comparison} have the same Hasse invariants at all finite places except at the prime $\mathfrak q$ above $p$ corresponding to $\rho'$. 
The following results from \cite{chen2025infinitelysupersingularprimesmumfords} show that all CM lifts of $x$ arising from all optimal embeddings $S\xhookrightarrow{} \cO$, where $S\subset F(\sqrt{-\lambda})$ is an order containing $\sqrt{-\lambda}$, are paired.

\subsubsection{Pairing at points without even order automorphisms}

\begin{proposition} [\cite{chen2025infinitelysupersingularprimesmumfords}*{Proposition~4.6}] \label{lem:pairwoaut}
    Let $p >3$ be a rational prime such that $p$ is unramified in $F$ and $B$ splits at every prime above $p$. Let $\lambda$ be a totally positive prime of $F$ above $p$ such that $\rho'(\lambda)$ is a uniformizer of $W$. For $x\in \mathscr{S}_{K_0}(k)$ without even order automorphisms,\footnote{The automorphisms are defined over $\bar{k}$. } points in the CM cycle lifting $x$ are paired, i.e., there is a map $$\{\text{lifts of }x\text{ admitting a special endomorphism }\sqrt{-\lambda}  \}\longrightarrow \{\langle v\rangle : v\in L(\cA_x), Q_F'(v) = \lambda\}/\Aut(x)$$ such that the fiber of every element in the image has size $2$. 
\end{proposition}

\subsubsection{Pairing at points with an even order automorphism}

\begin{proposition}[\cite{chen2025infinitelysupersingularprimesmumfords}*{Proposition~4.8}]\label{lem:pairingwithauto}
    Assume $B$ is split at every finite place. 
    Let $p$ be a sufficiently large rational prime that is totally split in $F$ and $\lambda$ be the totally positive prime of $F$ above $p$ corresponding to $\rho': F\xhookrightarrow{}W[p^{-1}]$. For $x\in \mathscr{S}_{K_0}(k)$ with an even order automorphism, there is a bijection $$\{\text{lifts of }x \text{ admitting a special endomorphism }\sqrt{-\lambda}\}\longrightarrow \{\langle v\rangle: v\in L(\cA_x), \, Q_F'(v) = \lambda\}/\Aut(x) $$ where the elements on the right-hand side are paired such that $\langle v\rangle$ and $\langle w\rangle$ are paired if and only if $v\perp w$. 
\end{proposition}

\section{Construction of principal divisors}

In this section, starting from a non-CM closed point $P$ on the Shimura curve $\Sh$, we construct a nonconstant rational function $f$ whose divisor is supported on the Hecke orbits of $P$. Thus every zero and pole of $f$ corresponds to an abelian variety isogenous to one given by $P$. Since supersingularity is invariant under isogeny, intersections of this divisor with suitable CM divisors on the integral model allow us to detect supersingular reduction of the abelian varieties given by $P$.

For the proof of the main theorem, we also need to control the signs of the evaluations of $f$ at real CM points. The sign changes of $f$ occur precisely at its real zeros and poles of odd order. We therefore study in \S\ref{sec:realHecke} complex conjugation on non-CM Hecke orbits and describe its fixed points. This prepares the analysis in \S\ref{sec:arch}.

\subsection{Hecke correspondences}

Let $(\mathcal{G}, \mathcal{X})$ be a Shimura datum and $\mathcal{K}\subset \mathcal{G}(\mathbb A_f)$ be a compact open subgroup.
The Hecke correspondence associated with $g\in \mathcal{G}(\mathbb A_f)$ is defined by
\[
\Sh_\mathcal{K}(\mathcal{G}, \mathcal{X})\xleftarrow{p_1}\Sh_{\mathcal{K}\cap g\mathcal{K}g^{-1}}(\mathcal{G},\mathcal X)
\xrightarrow{p_2}\Sh_\mathcal{K}(\mathcal{G},\mathcal X),
\] where $p_1([z,h])=[z,h], \, p_2([z,h])=[z,hg]$. It induces a Hecke operator on algebraic cycles by $T_g=(p_2)_*p_1^*$. Its action on points is $T_g([z,h]) =\sum_{i=1}^d[z,hk_i g]$, where $k_1,\dotsc,k_d$ are representatives for the right cosets $\mathcal{K}/(\mathcal{K}\cap g\mathcal{K}g^{-1})$. Equivalently, under $\mathcal{K}/(\mathcal{K}\cap g\mathcal{K}g^{-1}) \xrightarrow{\sim}\mathcal{K}g\mathcal{K} / \mathcal{K}, \, k(\mathcal{K}\cap g\mathcal{K}g^{-1}) \mapsto kg\mathcal{K}$, $T_g([z,h])=\sum_{i=1}^d[z,hg_i]$, where $g_1, \dotsc, g_d$ are representatives for the right cosets $\mathcal{K}g\mathcal{K} / \mathcal{K}$.

Let $\fp$ be a finite place at which $B$ is split, then $\mathcal{O}_{\fp} \simeq M_2(\cO_{F_{\fp}})$. Choose a uniformizer $\pi_{\fp}$ of $F_{\fp}$. Define the Hecke operator $T_{\fp}$ by the Hecke correspondence associated with $g \in \widehat{B}^\times$, where $g_{\fp} = \operatorname{diag}(\pi_{\mathfrak p},1)$ and $g_{\fq} = 1$ for $\fq \neq \fp$. 
Then $T_{\fp}([z,h]) = \sum_{i=1}^{N\fp+1}[z,h\gamma_i]$, where $\gamma_1, \dotsc, \gamma_{N\fp+1}$ are representatives for the cosets \[\mathrm{GL}_2(\cO_{F_{\fp}})\begin{pmatrix}\pi_{\fp}&0\\0&1\end{pmatrix}\mathrm{GL}_2(\cO_{F_{\fp}})/\mathrm{GL}_2(\cO_{F_{\fp}})\] parametrizing lattices between $\pi_{\fp}\cO_{F_{\fp}}^2$ and $\cO_{F_{\fp}}^2$ with quotient isomorphic to $\cO_{F_\fp} / \pi_{\fp}\cO_{F_\fp}$. 

Let $S$ be a finite set of finite places of $F$ at which $B$ is split. Fix a non-CM point $[z,g]\in\Sh(\mathbb{C})$. For $v\in S$, note that  $B_v^\times/(F_v^\times \mathcal{O}_v^\times) \simeq \mathrm{GL}_2(F_v)/(F_v^\times \mathrm{GL}_2(\cO_{F_v}))$ is the set of vertices of the Bruhat--Tits tree $\mathcal T_v$. The map
\[\prod_{v\in S}B_v^\times/(F_v^\times \mathcal{O}_v^\times)\longrightarrow \Sh(\mathbb C),\qquad([u_v])_{v\in S}\longmapsto [z,g(u_v)_{v\in S}]\]
identifies the product on the left with the Hecke orbit of $[z,g]$ generated by the operators $T_v$, $v\in S$. 
For injectivity, since $[z,g]$ is non-CM, an element of $B^\times$ fixing $z$ lies in $F^\times$. It therefore preserves the homothety class of the lattice at every $v\in S$. 

CM points in the CM cycles defined in \S\ref{sec:constructCM} by optimal embeddings of orders in the same CM extension $L/F$ lie in the same Hecke orbit. Indeed, by Skolem--Noether, after fixing an embedding $\phi:L\xhookrightarrow{}B$, all such points can be represented by $[\tilde{h},\widehat{\beta}]$, where $\tilde{h}$ is defined as in \eqref{eq:CMcyclecocharacter} and $\widehat{\beta}\in\widehat{B}^{\times}$. 

\begin{example}
    Suppose that $2$ is inert in $F$ and that $B$ is split at every finite place. For the two CM cycles corresponding to optimal embeddings of $\cO_L$ and $\cO_F+2\cO_L$, every point in the latter CM cycle has a unique neighbor in the former CM cycle under $T_{\fp_2}$.
    Indeed, under the identification $B_{\fp_2}\simeq M_2(F_{\fp_2})$, the local component of $\widehat{\beta}$ determines a lattice $\Lambda=\beta_{\fp_2}\cO_{F_{\fp_2}}^2$.
    By \Cref{lem:optemb}, for a point in the latter CM cycle, we have
    \[\phi(L_{\fp_2})\cap\End_{\cO_{F_{\fp_2}}}(\Lambda)=\phi(\cO_{F_{\fp_2}}+2\cO_{L,\fp_2}).\]
    In particular,
    \[
        2\phi(\cO_{L,\fp_2})\Lambda
        \subsetneq\Lambda
        \subsetneq\phi(\cO_{L,\fp_2})\Lambda.
    \]
    Thus $2\phi(\cO_{L,\fp_2})\Lambda$ is the unique index-$\mathrm{N}\fp_2$ sublattice of $\Lambda$ stable under $\phi(\cO_{L,\fp_2})$.
    Replacing $\Lambda$ by this sublattice and leaving the other local components unchanged gives a point in the former CM cycle under $T_{\fp_2}$.
\end{example}

\subsection{Rational function}

The construction of the principal divisor uses Hecke operators to produce a degree-zero divisor and then annihilate its class in the Jacobian. 

\begin{lemma} \label{lem:principal_1}
Let $\mathfrak l , \mathfrak m$ be finite places at which $B$ is split.
Suppose that $(T_{\mathfrak m})_{\Pic^0_{\Sh/F}}=[a_{\mathfrak m}]$ for some $a_{\mathfrak m}\in\mathbb Z$. Then, for an irreducible divisor $P$ on $\Sh$ over $F$, the divisor

\begin{equation} \label{eq:principal_divisor_1}
D_{\mathfrak l,\mathfrak m}(P)=(T_{\mathfrak m}-a_{\mathfrak m})
  (T_{\mathfrak l}-d_{\mathfrak l})P=T_{\mathfrak m}T_{\mathfrak l}(P)
  -d_{\mathfrak l}T_{\mathfrak m}(P)
  -a_{\mathfrak m}T_{\mathfrak l}(P)
  +a_{\mathfrak m}d_{\mathfrak l}P
\end{equation}
is principal over $F$. If $P$ is non-CM, some point in the support of $T_{\mathfrak m}T_{\mathfrak l}(P)$ has coefficient one in $D_{\mathfrak l,\mathfrak m}(P)$. 
\end{lemma}

\begin{proof}
The divisor $(T_{\mathfrak l}-d_{\mathfrak l})P$ has degree zero.
Its class is annihilated by $T_{\mathfrak m}-[a_{\mathfrak m}]$, so $D_{\mathfrak l,\mathfrak m}(P)$ is principal.

Write $P_{\overline F}$ as a sum of its distinct geometric points, and choose a Hecke orbit meeting its support. Assume first $\mathfrak{l}\neq\mathfrak{m}$. Identify this orbit with $\mathcal T_{\mathfrak l}\times\mathcal T_{\mathfrak m}$ as above, and choose a root in each tree. Among the points of $P_{\overline F}$ in this orbit, let $c_{\mathfrak{l}}$ be the greatest number of edges from the root in the $\mathfrak l$-coordinate. Among those whose $\mathfrak l$-coordinate is $c_{\mathfrak{l}}$ edges from its root, let $c_{\mathfrak{m}}$ be the greatest number of edges from the root in the $\mathfrak m$-coordinate. Choose a point $u=(u_{\mathfrak l}, u_{\mathfrak m})$ attaining both bounds. Let $w_{\mathfrak l}$ be a neighbor of $u_{\mathfrak l}$ farther from its root, and define $w_{\mathfrak m}$ similarly. Put $w=(w_{\mathfrak l},w_{\mathfrak m})$.
The coefficient of $w$ in $D_{\mathfrak l,\mathfrak m}(P_{\overline{F}})$ is one. 

If $\mathfrak{l}=\mathfrak{m}$, then identify the Hecke orbit with the Bruhat--Tits tree as above. Root the tree at any vertex, and choose a point $u$ among the points of $P_{\overline F}$ in this orbit with largest distance to the root, and continue the path from the root through $u$ for two more edges, ending at $w$.
The coefficient of $w$ in $D_{\mathfrak l, \mathfrak l}(P_{\overline{F}})$ is one. 
\end{proof}

\begin{rem}
If $\Sh$ has genus zero, then $\Pic^0_{\Sh/\overline{F}} =0$ and already $T_{\mathfrak l}(P)-d_{\mathfrak l}P$ is principal. 
\end{rem}
\begin{rem}
The hypothesis on the Hecke action on the Jacobian $J \simeq \Pic^0(\Sh/\overline{F})$ is automatic if $\Sh$ has genus one or if $\End(J)\simeq \mathbb{Z}$. 
\end{rem}

A proof analogous to that of \Cref{lem:principal_1} yields the following generalization. 
\begin{lemma}\label{lem:principal}
    Let $\mathfrak l , \mathfrak m$ be finite places at which $B$ is split. Let $\chi_{\mathfrak{m}}(x) \in \mathbb{Z}[x]$ be the minimal polynomial of $T_{\mathfrak m}$  on ${\Pic^0_{\Sh/F}}$.
 Then, for an irreducible divisor $P$ on $\Sh$ over $F$, the divisor
\begin{equation} \label{eq:principal_divisor}
D_{\mathfrak l,\mathfrak m}(P)=\chi_{\mathfrak{m}}(T_{\mathfrak m})(
  (T_{\mathfrak l}-d_{\mathfrak l})P)
\end{equation} is principal over $F$. If $P$ is non-CM, some point in the support of $T_{\mathfrak m}^{\deg \chi_{\mathfrak m}}T_{\mathfrak l}(P)$ has coefficient one in $D_{\mathfrak l,\mathfrak m}(P)$. 
\end{lemma}

\begin{rem}
    Under the assumption of \Cref{lem:principal_1}, we have $\chi_{\mathfrak m}(x) = x - a_{\mathfrak{m}}$ when $\Sh$ has positive genus, and set $\chi_{\mathfrak m} = 1$ if $\Sh$ has genus $0$. 
\end{rem}

Let $f$ be a nonzero function on $\Sh$ over $F$ such that $\operatorname{div}(f) = D_{\mathfrak{l}, \mathfrak{m}}(P)$. As in \S\ref{sec:intersection}, replace $f$ by $cf$ for some $c\in F^\times$ if necessary. Note that zeroes and poles of $f$ lie in Hecke orbits of $P$, and $f$ has some simple zero. 

\subsection{Real points in the Hecke orbit} \label{sec:realHecke}

Fix a real embedding $\rho:F\hookrightarrow\mathbb R$, and let $c$
denote complex conjugation on $\Sh_\rho(\mathbb C)$. Let $\mathfrak v$ be a finite place at which $B$ is split.
Since the Hecke correspondence $T_{\mathfrak v}$ is defined over $F$,
it satisfies
\[ c\bigl(T_{\mathfrak v}(D)\bigr)=T_{\mathfrak v}\bigl(c(D)\bigr)\] for any divisor $D$ on $\Sh_{\bC}$.
Consequently, if $D$ is invariant under $c$, then so is $T_{\mathfrak v}(D)$. In particular, for $[z,g]\in\Sh_\rho(\mathbb R)$, complex conjugation permutes the geometric points of $T_{\mathfrak v}([z,g])$, preserving their multiplicities.

We now describe this permutation when $\Sh(\bR)\neq\emptyset$. Choose $\mu\in\cO^\times$ satisfying $\mu^2=-\epsilon$, where $\epsilon$ is a unit of $F$ that is negative at $\rho$ and positive at the other real places. Consider a real non-CM point $[z,1]$, where $z\in Z_\mu = \{z\in \cH: \mu\overline z=z\}$. Complex conjugation acts on the Hecke orbit of $[z,1]$ by
\[c([z,g])=[\overline z,g]=[\mu\overline z,\mu g]=[z,\mu g].\]

Choose an identification
\[B_{\mathfrak v}\simeq M_2(F_{\mathfrak v}),\qquad\cO_{\mathfrak v}\simeq M_2(\cO_{F_{\mathfrak v}}),\] and put $\Lambda_0=\cO_{F_{\mathfrak v}}^2$. There is a bijection between $B_{\mathfrak v}^\times/(F_{\mathfrak{v}}^\times \mathcal{O}_{\mathfrak{v}}^\times)$ and the vertices of the Bruhat--Tits tree $\mathcal T_{\mathfrak v}$, which are homothety classes $[\Lambda]$ of $\cO_{F_{\mathfrak v}}$-lattices in $F_{\mathfrak v}^2$.
The local coordinate $u_{\mathfrak v}$ determines the vertex $[u_{\mathfrak v}\Lambda_0]$.
Under the non-CM Hecke-orbit identification established above, the complex conjugation is \[c([\Lambda])=[\mu \Lambda].\] The action is an involution since $\mu^2 = -\epsilon$ is a scalar. Moreover, $\mu \in\cO_{\mathfrak v}^\times \simeq \mathrm{GL}_2(\cO_{F_{\mathfrak v}})$ fixes $[\Lambda_0]$. Multiplication by $\mu$ preserves lattice inclusions and hence adjacency, so it permutes the neighbors of $[\Lambda_0]$, which represent the points of $T_{\mathfrak v}([z,1])$.

\begin{lemma} \label{lem:realHecke}
Let $\mathfrak v$ be a finite place at which $B$ is split. Assume the base vertex $[\Lambda_0]$ corresponds to a real non-CM point.  
Suppose that $\cO_{F_{\mathfrak v}}[\mu]=\cO_{F_{\mathfrak v}(\mu)}$.
Then the vertices of $\mathcal T_{\mathfrak v}$ fixed by complex conjugation are described as follows:
\begin{enumerate}
\item If $\mathfrak v$ splits in $F(\mu)$, they form a bi-infinite geodesic through the base vertex $[\Lambda_0]$. For every $m\ge1$, exactly two fixed vertices have distance $m$ from $[\Lambda_0]$.
\item If $\mathfrak v$ is inert in $F(\mu)$, the only fixed vertex is $[\Lambda_0]$. There are no fixed vertices at positive distance from $[\Lambda_0]$.
\item If $\mathfrak v$ ramifies in $F(\mu)$, exactly one fixed vertex has distance one from $[\Lambda_0]$, and none has distance $\ge2$.
\end{enumerate}
\end{lemma}

\begin{proof}
A vertex is fixed by complex conjugation precisely when $\mu\Lambda=a\Lambda$ for some $a\in F_{\mathfrak v}^\times$. Comparison of determinants gives $a\in \cO_{F_{\mathfrak v}}^\times$, so that $a\Lambda = \Lambda$.

In the split case, $F_{\mathfrak v}(\mu)\simeq F_{\mathfrak v}\times F_{\mathfrak v}$ and $\cO_{F_{\mathfrak v}(\mu)}\simeq \cO_{F_{\mathfrak v}}\times \cO_{F_{\mathfrak v}}$. Its two idempotents decompose every lattice $\Lambda$ satisfying $\mu \Lambda \subseteq \Lambda$ into two sublattices consisting of eigenvectors.
Choose an eigenbasis $e_+,e_-$ of $F_{\mathfrak{v}}^2$ so that $\Lambda_0 = \cO_{F_{\mathfrak{v}}} e_+ + \cO_{F_{\mathfrak{v}}} e_-$.
For a uniformizer $\pi$ of $F_{\mathfrak v}$, the fixed vertices are therefore exactly
\[
v_j=[\cO_{F_{\mathfrak v}}\pi^j e_+\oplus \cO_{F_{\mathfrak v}}e_-],\qquad j\in\mathbb Z.
\]
Consecutive vertices are adjacent, $v_0=[\Lambda_0]$, and $d(v_0,v_j)=|j|$. 

If $F_{\mathfrak v}(\mu)$ is a field, identify $F_{\mathfrak{v}}^2$ with the one-dimensional $F_{\mathfrak v}(\mu)$-vector space. The lattices stable under $\mu$ are precisely the fractional ideals of $\cO_{F_{\mathfrak v}(\mu)}$. In the unramified case, these are $\pi^j\cO_{F_{\mathfrak v}(\mu)}$, so they all represent the same vertex $[\Lambda_0]$. In the ramified case, choose a uniformizer $\Pi$ of $F_{\mathfrak v}(\mu)$, then there are exactly two homothety classes, represented by $\cO_{F_{\mathfrak v}(\mu)}$ and $\Pi\cO_{F_{\mathfrak v}(\mu)}$. They are adjacent because $\cO_{F_{\mathfrak v}(\mu)}/\Pi\cO_{F_{\mathfrak v}(\mu)}$ is one-dimensional over the residue field of $F_{\mathfrak v}$. The base vertex is one of these endpoints.
\end{proof}

\begin{rem}
The hypothesis $\cO_{F_{\mathfrak v}}[\mu]=\cO_{F_{\mathfrak v}(\mu)}$ holds automatically when $\mathfrak v\nmid2$. At a dyadic place it must be checked separately. When $F$ has narrow class number $1$ and $2$ is inert in $F$, the dyadic place ramifies in $F(\mu)$ and $\cO_{F_{\mathfrak v}}[\mu]$ is maximal,
so case~(3) applies.
\end{rem}

\section{Archimedean place}\label{sec:arch}
In this section, we study the real points of Shimura curves and establish the equidistribution result needed to control the archimedean contribution. The main result is \Cref{prop:equidistribution}. In \S\ref{sec:one_geodesic}, we first recall the description and formulate the equidistribution result obtained in \cite{chen2025infinitelysupersingularprimesmumfords}, where, under the additional assumptions on $F$, the real points of the Shimura curve under each embedding are given by the image of a single geodesic in the upper half-plane. In \S\ref{sec:realCM}, we require only that $2$ be inert in $F$. Although the real points may now arise from multiple geodesics, they still admit an explicit description, which allows us to establish a corresponding equidistribution result \Cref{prop:equidistribution_final} in \S\ref{sec:equidis}. Finally, we describe the action of Hecke correspondences on the real points of the Shimura curve and combine this description with the equidistribution results to establish \Cref{prop:equidistribution}.

\subsection{Notation and setup}

For $\tau \in \Gal(\overline{\bQ}/\bQ)$, denote by ${}^{\tau\!}B$ the quaternion algebra with $\inv_{v}({}^{\tau\!}B) = \inv_{\tau\circ v}(B)$ for all infinite places $v$ of $F$ and $\inv_v({}^{\tau\!}B) = \inv_{v}(B)$ for all finite places $v$ of $F$.
For a CM cycle corresponding to optimal embeddings $R\xhookrightarrow{}\cO_B$, where $R$ is an $\cO_F$-order in a CM extension of $F$, its conjugate on the conjugate Shimura curve corresponds to optimal embeddings $R\xhookrightarrow{}\cO_{{}^{\tau\!}B}$, where $\cO_{{}^{\tau\!}B}$ is a maximal order of ${}^{\tau\!}B$ (see \cite{MR654325}*{\MakeUppercase{\romannumeral 5}} and \cite{MR2666906}*{1.4}). %${}^{\tau\!}B_{\fp}\simeq B_{\fp}$ at all finite primes $\fp$ of $F$ 
From now on, assume $B$ is split at every finite place. 

Let $n = [F:\bQ]$ and $\rho_1, \dotsc, \rho_n:F\xhookrightarrow{}\bR$ be distinct embeddings of $F$ into $\bR$. 
For each $i=1, \dotsc, n$, let $F_i = F(\sqrt{-\epsilon_i})$, where $\epsilon_i$ is a unit of $F$ that is negative at $\rho_i$ and positive at the other real places, and denote by $B_i$ the quaternion algebra over $F$ unramified at all finite places and exactly one of the real places $\rho_i$. Under the assumption that $F$ has only one prime above $2$, we have $B_i\simeq \left(\frac{-\epsilon_i, -1}{F}\right)$ \footnote{This is the quaternion algebra unramified at all odd primes and exactly one of the real places $\rho_i$ of $F$.} and can be realized as \begin{equation}\label{eq:quaternionalg}B_i \simeq \left\{\begin{pmatrix}
    a & b \\ -b' & a'
\end{pmatrix}: a,b \in F(\sqrt{-\epsilon_i})\right\},\end{equation}  where $'$ denotes the nontrivial involution of $F(\sqrt{-\epsilon_i})/F$. Let \begin{equation}\label{eq:mu}\mu = \begin{pmatrix}
    \sqrt{-\epsilon_i} & 0 \\ 0 & -\sqrt{-\epsilon_i}
\end{pmatrix}, \, \nu = \begin{pmatrix}
    0 & 1 \\ -1 & 0
\end{pmatrix}, \, \mu\nu = \begin{pmatrix}
    0 & \sqrt{-\epsilon_i} \\ \sqrt{-\epsilon_i} & 0
\end{pmatrix}.\end{equation} 
We may assume the maximal order contains $\mu, \nu$ by choosing appropriate identification \eqref{eq:quaternionalg}. 

Let $\varphi_i: \mathcal{H}\to \widetilde{\Gamma}_i \backslash \mathcal{H}$ denote the natural map, where $\widetilde{\Gamma}_i\subset B_i$ is defined as in \S\ref{sec:ShimuraDatum}. 
According to Shimura \cite{MR572971}*{4.2}, the action of complex conjugation on the Shimura curve $\widetilde{\Gamma}_i \backslash \mathcal{H}$ satisfies \[\overline{\varphi_i(z)} = \varphi_i(\alpha(\bar{z})),\] 
for any $\alpha\in F^\times\cO^\times$ with $\rho_i(\nrd(\alpha)) <0$. 
Let \begin{equation}\label{eq:Ueps}U(\epsilon_i) := \{ \alpha \in \mathcal{O}^\times :\trd(\alpha) = 0, \nrd(\alpha) = \epsilon_i\} = \{ \alpha \in \mathcal{O}^\times : \alpha^2 = -\epsilon_i\}\end{equation} and for each $\alpha \in U(\epsilon_i)$, put \[Z_{\alpha} := \{z\in \mathcal{H}: \alpha(\overline{z}) = z\}.\] 
Fix an extension $\rho_{i,1}$ of $\rho_{i}$ to $F(\sqrt{-\epsilon_i})$ and let $u_i$ be the generator of $\ker(\mathcal{O}_F[\sqrt{-\epsilon_i}]^\times \xrightarrow{\Nm} \mathcal{O}_F^\times)$ with $\rho_{i,1}(u_i)>1$.\footnote{The rank of $\ker(\mathcal{O}_F[\sqrt{-\epsilon_i}]^\times \xrightarrow{\Nm} \mathcal{O}_F^\times)$ is $1$. Thus, $\ker(\mathcal{O}_F[\sqrt{-\epsilon_i}]^\times \xrightarrow{\Nm} \mathcal{O}_F^\times) = \{\pm u_i^m:m\in\bZ\}$.} 

In \S\ref{sec:realCM} and \S\ref{sec:realptsHecke}, when  considering a single real embedding, we suppress the subscripts. 

\subsection{One geodesic case} \label{sec:one_geodesic}
Assume $\mathcal{O}_F[\sqrt{-\epsilon_i}]$ is the maximal order of $F(\sqrt{-\epsilon_i})$ and $F(\sqrt{-\epsilon_i})$ has class number $h(F(\sqrt{-\epsilon_i})) = 1$ for all $i=1, \dots,n$. Then the real points of each conjugate Shimura curve is the image of one geodesic $Z_{\alpha_i}$ and we may assume $Z_{\alpha_i} = \{iy:y>0\}$ by choosing appropriate embeddings $B_i\xhookrightarrow{}M_{2}(\bR)$.

A fundamental domain for $\varphi_i(Z_{\alpha_i})$ is $[i, i\rho_{i,1}(u_i)]$ with its endpoints identified, and for $1 < y < \rho_{i,1}(u_i)$, we have \begin{align*}
    \varphi_i(i\rho_{i,1}(u_i)^2y) &= \varphi_i(i y), \\
    \varphi_i(i\rho_{i,1}(u_i)y) &= \varphi_i\left(i \frac{\rho_{i,1}(u_i)}{y}\right).
\end{align*}

For a CM point $x+iy\in \mathcal{H}$ corresponding to an embedding $L = F(\sqrt{-\lambda}) \xhookrightarrow{} B_i$, where $\lambda$ is a totally positive prime $\lambda$ of $F$ and $-\lambda$ is a square modulo $4$, the norm equation $\lambda = bb'$ with $b\in \mathcal{O}_F[\sqrt{-\epsilon_i}]$ gives two points $\varphi_i\left(i\sqrt{\rho_{i,1}\left(\frac{b}{b'}\right)}\right)$ and $\varphi_i\left(i\rho_{i,1}(u_i)\sqrt{\rho_{i,1}\left(\frac{b}{b'}\right)}\right)$ on $\varphi_{i}(Z_{\alpha_i})$. Recall that each of the two CM cycles  defined by optimal embeddings of $\cO_{F(\sqrt{-\lambda})}$ and $\cO_{F}+\fp_2\cO_{F(\sqrt{-\lambda})}$ has a unique real point.
The two real CM points are precisely the two points obtained from the norm equation.
Under the homeomorphism $\vartheta_i: \varphi_i(Z_{\alpha_i}) \to \mathbb{R}/(\log \rho_{i,1}(u_i))\bZ$, the two real CM points $\varphi_i(z_{i,1}), \varphi_i(z_{i,2})\in\varphi_i(Z_{\alpha_i})$ are related by $$\vartheta_i(\varphi_i(z_{i,2})) = \vartheta_i(\varphi_i(\rho_{i,1}(u_i) z_{i,1}))=-\vartheta_i (\varphi_i(z_{i,1})).$$

The equidistribution result in \cite{chen2025infinitelysupersingularprimesmumfords}*{\S5.3} gives the following. 
\begin{proposition} %\label{prop:equidistribution}
    Let $S = \{\fq_1, \dotsc, \fq_r\}$ be a finite set of odd prime ideals of $F$. Let $I \subseteq \{1,2,\dotsc, [F:\bQ]\}$ with a partition $I = I_+ \sqcup I_{-}$.
    For each $i\in I$, let $R_i$ denote the reflection $x\mapsto -x$ on the circle $\mathbb{R}/(\log \rho_{i,1}(u_i))\bZ \simeq \varphi_i(Z_{\alpha_i})$ and let $\Sigma_i \subset \varphi_i(Z_{\alpha_i})$ be a nonempty finite subset of even cardinality that is not invariant under $R_i$. Label the open segments of $\varphi_i(Z_{\alpha_i}) \backslash \Sigma_i$ alternately by $+$ and $-$. There exists a prime ideal $\fq$ of $F$ generated by some totally positive $\lambda\in\cO_F$ satisfying the following: \begin{enumerate}
        \item $-\lambda$ is a nonzero square modulo $8\fq_1\dotsc\fq_r$; 
        \item the real CM points $\varphi_i(z_{i,1}), \varphi_{i}(z_{i,2})$ lie in open segments with opposite labels for each  $i\in I_{-}$ and same label for each $i\in I_{+}$;
        \item $\fq$ lies above a rational prime that is totally split in $F$. 
    \end{enumerate}
\end{proposition}

\begin{rem}
Let $f$ be a nonconstant rational function on $\Sh$. It defines an $F$-morphism \(f:\Sh\to\mathbb P^1_F\). At the real embedding $\rho_i$, set
\begin{equation}
 \Sigma_i(f)=\{x\in \Sh_{\rho_i}(\bR) \simeq \varphi_i(Z_{\alpha_i}):\operatorname{ord}_x(f)\ \text{is odd}\}.
\end{equation}The sign of $f$ changes across \(x\) exactly when $\operatorname{ord}_x(f)$ is odd. Thus, away from all zeros and poles, the alternating labels defined by $\Sigma_i(f)$ agree with the signs of \(f\), up to exchanging $+$ and $-$.
\end{rem}

\subsection{Real CM points} \label{sec:realCM} 
Assume $2$ is inert in $F$. 
This assumption leads to the following conditions. 
\begin{lemma}
Suppose that $F$ is a totally real number field with odd narrow class number, and $2$ is inert in $F$. Let $-\epsilon\in\mathcal O_F^\times \backslash \mathcal{O}_F^{\times 2}$ and $E = F(\sqrt{-\epsilon})$.
Then the maximal order $\mathcal O_E=\mathcal O_F[\sqrt{-\epsilon}]$, and the unique prime above $2$ ramifies in $E$. Moreover, the class number of $E$ is odd.
\end{lemma}

We first determine a fundamental domain for each real geodesic under its stabilizer in $\widetilde{\Gamma}$ in the next two lemmas.

\begin{lemma}\label{lem:maxordernv}
Let $B \simeq \left(\frac{-\epsilon, -1}{F}\right)$ be a quaternion algebra over a number field $F$ and $\mu,\nu \in B$ satisfy $
\mu^2=-\epsilon,
\nu^2=-1,
\nu \mu = -\mu \nu $. Suppose $E = F(\mu) \simeq F(\sqrt{-\epsilon})$ is a quadratic field extension of $F$ and $\cO_F[\mu]$ is the maximal order of $E$. If $\mathcal O$ is a maximal order containing $\mu$, then $\mathcal O\cap E\nu=\mathfrak a\nu$ for a fractional $\cO_E$-ideal  $\mathfrak a$ satisfying
\[\Nm_{E/F}(\mathfrak a)=\mathcal O_F.
\]
\end{lemma}
\begin{proof}
It suffices to prove the assertion locally. Let $v$ be a finite place of $F$. If $B_v$ is division, then $\cO_v$ is the unique maximal order containing all elements of $B_v$ that are integral over $\cO_{F_v}$, and it follows from $\nu^{-1}=-\nu$ that $\mathfrak a_v=\mathcal O_{E_v}$.
Suppose $B_v$ is split, and identify $B_v=\operatorname{End}_{F_v}(V)$ with $\dim_{F_v}(V) = 2$. Let $\mathcal{O}_0$ be a maximal order of $B$ containing $\mu,\nu$. There are lattices $\Lambda, \Lambda_0 \subset V$ such that $\mathcal O_v
=\operatorname{End}_{\mathcal O_{F_v}}(\Lambda)$ and $\mathcal O_{0,v}
=\operatorname{End}_{\mathcal O_{F_v}}(\Lambda_0)$. Then $E_v = E\otimes_F F_v \xhookrightarrow{} B_v$ (resp. $\cO_{E_v} = \cO_{E} \otimes_{\cO_F} \cO_{F_v} \xhookrightarrow{}\cO_v$) gives $V$ (resp. $\Lambda, \Lambda_0$) the structure of a rank $1$ free module over $E_v$ (resp. $\cO_{E_v}$). Fix $ V = E_v$, then $B_v = \End_{F_v}(E_v)$, and $\Lambda = t_v \Lambda_0$ for some $t_v\in E_v^{\times}$. Note that conjugation by $t_v$ preserves $E_v \nu $. Then \[
\mathfrak a_v\nu=\mathcal O_v\cap E_v\nu=t_v(\mathcal O_{0,v}\cap E_v\nu)t_v^{-1}= t_v(\mathcal O_{E_v}\nu) t_v^{-1} = \frac{t_v}{t_v'}\mathcal O_{E_v}\nu,
\] where $'$ denotes the nontrivial involution of $E_{v} / F_{v}$.
As $\Nm_{E_v/F_v}(t_v/t_v')=1$, this gives $\Nm_{E_v/F_v}(\mathfrak a_v)=\mathcal O_{F_v}$.
\end{proof}

\begin{rem}
Under the standing assumptions, the distinct geodesic images $\varphi(Z_\alpha)$, for $\alpha\in U(\epsilon)$, are parametrized by $\Cl(E)/(c\sim c^{-1})$.
More precisely, choose $g\in B^\times$ with $\rho(\nrd(g))>0$ such that $g\alpha g^{-1}=\mu$, and write $(g\mathcal O g^{-1})\cap E\nu=\mathfrak a_\alpha\nu$.
Then $\varphi(Z_\alpha)$ corresponds to $\{[\mathfrak a_\alpha],[\mathfrak a_\alpha]^{-1}\}$.
In particular, there are $(h(E)+1)/2$ distinct geodesic images.
\end{rem}

\begin{lemma} \label{lem:geodesicstablizer}
    Let $\alpha \in U(\epsilon)$ as defined in \eqref{eq:Ueps} and write $\alpha = \beta \mu \beta^{-1}$ for some $\beta \in B^\times$. The corresponding geodesic $Z_{\alpha} = \beta\cdot Z_{\mu}$. Define the fractional $\cO_{F(\sqrt{-\epsilon})}$-ideal $\mathfrak{a}$ by $(\beta^{-1} \cO \beta) \cap F(\mu)\nu = \mathfrak{a} \nu$ as in \Cref{lem:maxordernv}. 
    \begin{enumerate}
        \item If $\mathfrak{a}$ is not principal, then the stabilizer of $Z_{\alpha}$ in $\widetilde{\Gamma} = \cO_F^\times \cO^1$ is $\cO_F^\times \ker(\mathcal{O}_F[\alpha]^\times \xrightarrow{\Nm} \mathcal{O}_F^\times)$. 
        \item If $\mathfrak{a}$ is principal, then the stabilizer of $Z_{\alpha}$ in $\widetilde{\Gamma} = \cO_F^\times \cO^1$ is $$\cO_F^\times \left(\ker(\mathcal{O}_F[\alpha]^\times \xrightarrow{\Nm} \mathcal{O}_F^\times) \bigsqcup  \beta  \{ a \in F(\mu)^\times : \mathfrak{a} = (a),\, aa' = 1\} \nu \beta^{-1}\right).$$ 
    \end{enumerate}
    In particular, for $iy \in Z_{\mu}$, we have in both cases, \[\varphi(\beta\cdot i \rho(u)^2 y) = \varphi(\beta \cdot iy),\] and in the second case, \[\varphi(\beta \cdot iy ) = \varphi\left(\beta \cdot i \rho\left(\frac{a}{a'}\right)\frac{1}{y}\right).\] 
\end{lemma}
\begin{proof}
    The stabilizer of $Z_{\alpha}$ in $\cO^1$ is $\cO^1 \bigcap \beta \left( F(\mu) \bigsqcup F(\mu)\nu \right)\beta^{-1}$. 
    Since $\beta^{-1} \cO \beta$ is a maximal order of $B$ containing $\mu$, we have $(\beta^{-1} \cO \beta) \cap F(\mu) \nu = \mathfrak{a}\nu$ for a fractional $\cO_{F(\mu)}$-ideal $\mathfrak{a}$ satisfying $\Nm_{F(\mu)/F}(\mathfrak{a}) = \cO_F$. If $\mathfrak{a}$ is not principal, then $\beta^{-1} \cO^1 \beta \cap F(\mu)\nu = \emptyset$. Note that $\Nm_{F(\sqrt{-\epsilon})/F}\left(\cO_{F(\sqrt{-\epsilon})}^\times\right) \subset \cO_F^{\times2} \sqcup \epsilon \cO_F^{\times 2}$ and $\Nm_{F(\sqrt{-\epsilon})/F}\left(\sqrt{-\epsilon}\right)  = \epsilon  $. If $\mathfrak{a}$ is principal, we can write $\mathfrak{a} = (a)$ for some $a\in F(\sqrt{-\epsilon})$ with $aa' = 1$ and two different choices of $a$ differ by a unit with norm $1$ over $F$. 
\end{proof}

We next determine on which geodesic image to locate the two real CM points associated with $F(\sqrt{-\lambda})$ and express their positions in terms of solutions to the norm equation. 

\begin{lemma} \label{lem:realCMcondition}
    Let $\alpha \in U(\epsilon)$ as defined in \eqref{eq:Ueps} and write $\alpha = \beta \mu \beta^{-1}$ for some $\beta \in B^\times$. The corresponding geodesic $Z_{\alpha} = \beta\cdot Z_{\mu}$. Define the fractional $\cO_{F(\sqrt{-\epsilon})}$-ideal $\mathfrak{a}$ by $(\beta^{-1} \cO \beta) \cap F(\mu)\nu = \mathfrak{a} \nu$ as in \Cref{lem:maxordernv}. For a totally positive prime $\lambda$ of $F$ such that $-\lambda$ is a square modulo $4$, the ideal $\lambda\cO_F$ splits in $F(\sqrt{-\epsilon})$. Write $\lambda\cO_{F(\sqrt{-\epsilon})} = \mathfrak{q}\mathfrak{q}'$, where $\mathfrak{q}, \mathfrak{q}'$ are the prime ideals above $\lambda$. The real point of the CM cycle defined by optimal embeddings of $\cO_{F(\sqrt{-\lambda})}$ or $\cO_F[\sqrt{-\lambda}]$ lies on $Z_{\alpha}$ if and only if $[\mathfrak{a}] = [\mathfrak{q}]$ or $[\mathfrak{a}] = [\mathfrak{q}']$ in the class group of $F(\sqrt{-\epsilon})$. In this case, both of the real points corresponding to optimal embeddings of $\cO_{F(\sqrt{-\lambda})}$ and $\cO_F[\sqrt{-\lambda}]$ lie in $\varphi(Z_{\alpha})$, and the two real CM points  are given by $\varphi\left(\beta \cdot i \sqrt{\rho\left(\frac{b}{b'}\right)}\right)$ and $\varphi\left(\beta \cdot i \rho(u)\sqrt{\rho\left(\frac{b}{b'}\right)}\right)$, where $b\in \mathfrak{a}$ satisfies the norm equation $\lambda = \Nm_{F(\sqrt{-\epsilon})/F}(b)$.  
\end{lemma}
\begin{proof}
    The splitting of $\lambda\cO_F$ in $F(\sqrt{-\epsilon})$ follows from quadratic reciprocity and the assumptions on $\lambda, \epsilon$. Let $z \in \cH$ be a CM point corresponding to an embedding $\phi: F(\sqrt{-\lambda}) \to B$ with $\phi(\sqrt{-\lambda}) \in \cO$. If $z = \beta\cdot iy \in Z_{\alpha}$, then the calculation in the one geodesic case implies that $$\beta^{-1} \phi(\sqrt{-\lambda}) \beta = \begin{pmatrix}
        a\sqrt{-\epsilon} & b \\ -b' & -a\sqrt{-\epsilon}
    \end{pmatrix} \in \beta^{-1} \cO \beta \cap F(\mu) \nu = \mathfrak{a} \nu,$$ i.e., we have $a = 0$ and $\lambda  = bb'$ for $b \in \mathfrak{a}$. Then $\mathfrak{q} := b\mathfrak{a}^{-1}$ is an integral ideal of $F(\sqrt{-\epsilon})$ satisfying $\Nm_{F(\sqrt{-\epsilon})/F}(\fq) = bb' \mathfrak{a}^{-1} (\mathfrak{a}^{-1})' = \lambda\cO_F$. In this case, we have $[\mathfrak{a}] = [\mathfrak{q}^{-1}] = [\mathfrak{q}']$ in the class group. Conversely, assume $\lambda \cO_{F(\sqrt{-\epsilon})} = \mathfrak{q}\mathfrak{q}'$ for prime ideals $\mathfrak{q}, \mathfrak{q}'$ and $[\mathfrak{a}] = [\mathfrak{q}']$, then $[\mathfrak{a}] = [\mathfrak{q}^{-1}]$ and let $b$ be a generator of $\mathfrak{a}\mathfrak{q}$ satisfying $bb' = \lambda$. This is always possible since $\sigma\circ \Nm_{F(\sqrt{-\epsilon})/F} $  is strictly positive on $F(\sqrt{-\epsilon})^\times$ for all embeddings  $\sigma:F\xhookrightarrow{} \mathbb{R}$ with $\sigma \neq \rho$ and $\Nm_{F(\sqrt{-\epsilon})/F}\left(\cO_{F(\sqrt{-\epsilon})}^\times\right) \subset \cO_F^{\times2} \sqcup \epsilon \cO_F^{\times 2}$ with $\Nm_{F(\sqrt{-\epsilon})/F}\left(\sqrt{-\epsilon}\right)  = \epsilon  $. Then $\beta \begin{pmatrix}
        0 & b \\ -b' &0
    \end{pmatrix} \beta^{-1} \in \cO$ stabilizes $\beta \cdot i \sqrt{\rho\left(\frac{b}{b'}\right)} \in Z_{\alpha}$. 

    Suppose we have $b_i \in \mathfrak{a}, i=1,2$, such that $\lambda = \Nm_{F(\sqrt{-\epsilon})/F}(b_i)$ and $b_i\mathfrak{a}^{-1}$ is a prime ideal above $\lambda \cO_F$. Then we have $b_1 \mathfrak{a}^{-1} = b_2 \mathfrak{a}^{-1}$ or $b_1 b_2 \mathfrak{a}^{-2} = \lambda \cO_{F(\sqrt{-\epsilon})}$. In the first case, $b_2 = u_1 b_1$ for some $u_1 \in \ker(\mathcal{O}_F[\alpha]^\times \xrightarrow{\Nm} \mathcal{O}_F^\times)= \{\pm u^m:m\in\bZ\}$, then $\sqrt{\rho\left(\frac{b_2}{b_2'}\right)} =|\rho(u_1)|\sqrt{\rho\left(\frac{b_1}{b_1'}\right)} $. 
    In the second case, since the class number of $F(\sqrt{-\epsilon})$ is odd, the fractional ideal $\mathfrak{a}$ is principal, and we can write $\mathfrak{a} = (a)$ for some $a\in F(\sqrt{-\epsilon})$ with $aa' = 1$ as in \Cref{lem:geodesicstablizer}. It follows that $b_1b_2 = u_2 a^2 \lambda$ for some $u_2 \in \ker(\mathcal{O}_F[\alpha]^\times \xrightarrow{\Nm} \mathcal{O}_F^\times)= \{\pm u^m:m\in\bZ\}$, and then $\sqrt{\rho\left(\frac{b_2}{b_2'}\right)} =|\rho(u_2)|\rho\left(\frac{a}{a'}\right)\sqrt{\rho\left(\frac{b_1'}{b_1}\right)} $. Recall that in this case, $\varphi(\beta \cdot iy ) = \varphi\left(\beta \cdot i \rho\left(\frac{a}{a'}\right)\frac{1}{y}\right)$ for all $y>0$.
\end{proof}

\subsection{Equidistribution} \label{sec:equidis}
 
The real CM points on the geodesic $\beta\cdot \{iy:y>0\}$ are $\beta\cdot i \sqrt{\frac{\rho_{i,1}(b_i)}{\rho_{i,1}(b_i')}}$ for some $b_i \in F_i$ satisfying $\lambda = \Nm_{F_i/F}(b_i)$, where $\rho_{i,1}$ is the chosen real place of $F_i = F(\sqrt{-\epsilon_i})$ above $\rho_i$ and $\lambda\in F$ is totally positive. Recall that $u_i$ is the generator of $\ker(\cO_{F(\sqrt{-\epsilon_i})}^\times \to \cO_F^\times)$ with $\rho_{i,1}(u_i) > 1$. 
Let $\cF =F_1\cdots F_n$ be the compositum.

Assume $2$ is inert in $F$. Consider the exact sequence \begin{equation}1 \to (\prod_{v | \rho_i} \mathbb{R}^{\times} \prod_{v|\infty, v\nmid\rho_i} \mathbb{C}^\times)/\mathcal{O}_{F_i}^\times \to \mathbb{A}_{F_i}^\times /(F_i^\times (\prod_{\mathfrak{p}\nmid \infty}\mathcal{O}_{(F_i)_\mathfrak{p}}^\times)) \to \Cl(F_i) \to 1.\end{equation} When $h(F_i) = 1$, we constructed a Hecke character through  $$(\prod_{v | \rho_i} \mathbb{R}^\times \prod_{v|\infty, v\nmid\rho_i} \mathbb{C}^\times)/\mathcal{O}_{F_i}^\times \xrightarrow{((x, y), (z_j)_{j\neq i}) \mapsto \frac{1}{2}\log |\frac{x}{y}|} \bR/(\log \rho_{i,1}(u_i))\bZ. $$ Now we need to extend this to \begin{equation}\mathbb{A}_{F_i}^\times /(F_i^\times (\prod_{\mathfrak{p}\nmid \infty}\mathcal{O}_{(F_i)_\mathfrak{p}}^\times)) \to G_i := I_{F_i} \times \bR/(\log \rho_{i,1}(u_i))\bZ \bigg/ \left\{\left((b), \frac{1}{2}\log \left|\frac{\rho_{i,1}(b)}{\rho_{i,1}(b')}\right|\right): b\in F_i^\times\right\},\end{equation} where $I_{F_i}$ denotes the group of nonzero fractional ideals of $F_i$. Note that $G_i$ is an extension \begin{equation}\label{eq:G_i} 0\to \bR/(\log \rho_{i,1}(u_i))\bZ \to G_i \to \Cl(F_i)\to 0,\end{equation} and in particular it is compact. Define $\widetilde{\chi}_i: \mathbb{A}_{F_i}^\times \to G_i$ by \begin{equation} 
    \widetilde{\chi}_i ((a_{\fp})_{\fp}) = \left[\left(\prod_{\fp \nmid \infty} \fp^{v_{\fp}(a_{\fp})}, \frac{1}{2}\log \left|\frac{a_{\rho_{i,1}}}{a_{\rho_{i,2}}}\right|\right)\right],
\end{equation} where $\rho_{i,2}$ is the other real place above $\rho_i$. By construction, $\widetilde{\chi}_i$ factors through $\mathbb{A}_{F_i}^\times /(F_i^\times (\prod_{\mathfrak{p}\nmid \infty}\mathcal{O}_{(F_i)_\mathfrak{p}}^\times))$. Define the Hecke character \begin{equation}\label{eq:Heckecharacter}\chi_{\infty} = (\chi_1, \dotsc, \chi_n) = (\widetilde{\chi}_1\circ \Nm_{\mathcal{F}/F_1}, \dotsc, \widetilde{\chi}_n\circ \Nm_{\mathcal{F}/F_n}): \mathbb{A}_{\mathcal{F}}^\times \to \prod_{i=1}^n G_i.\end{equation} 
Given a finite set $S = \{\fq_1, \dotsc, \fq_r\}$ of odd prime ideals of $F$, we have the modulus $\fm = \fm_0\fm_{\infty} = 8\fq_1\dotsc\fq_r\prod_{\fp\text{ real}}\fp$ and the canonical homomorphism $\pi_{\fm}:\bA_{F}^\times \to C_{\fm}$ realizing the ray class group $C_{\fm}$ as a quotient of $\bA_{F}^\times$. Define a Hecke character \begin{equation} \label{eq:Heckecharacterfull}
\chi = (\chi_0, \chi_{\infty}):\bA_{\cF}^\times \to C_{\fm} \times \left(\prod_{i=1}^n G_i\right), \end{equation} where $\chi_0 = \pi_{\mathfrak m} \circ \Nm_{\mathcal{F}/F}$ and $\chi_{\infty}$ is defined  by \eqref{eq:Heckecharacter}. 
\begin{lemma} \label{lem:Heckeimage}
    Under the assumption that $F$ has narrow class number $1$ and $2$ is inert in $F$, the Hecke character $\chi = (\chi_0, \chi_{\infty}):\bA_{\cF}^\times \to C_{\fm} \times \left(\prod_{i=1}^n G_i\right)$ has image $C_{\mathfrak m}^0 \times \left(\prod_{i=1}^n G_i\right)$, where $C_{\mathfrak m}^0 = \ker(C_{\mathfrak m} \to \Gal(\mathcal{F}/F))$.
\end{lemma}
\begin{proof}
    Each $F_i$ is contained in the ray class field modulo $\mathfrak m$, and so is the compositum $\mathcal{F}$. Class field theory gives $\chi_0(\mathbb{A}_{\mathcal{F}}^\times) = C_{\mathfrak m}^0$.
    
    Since $[\mathcal{F}: F_i]$ is a power of $2$ and $h(F_i)$ is odd, given arbitrary $c_i \in \Cl(F_i)$, we can choose an ideal $\mathfrak{a}_i$ of $F_i$ such that $[\mathfrak{a}_i]^{2[\mathcal{F}:F_i]} = c_i$. For any ideal $\mathfrak{b}_i$ of $F_i$, we have %$\left[\Nm_{\mathcal{F}/F_i}\left(\prod_{j=1}^n \mathfrak{a}_j \cO_{\mathcal{F}} \right)\right] = c_i$ for each $i=1, \dotsc, n$.  Indeed, 
        $\Nm_{\mathcal{F}/F_i}\left( \mathfrak{b}_i \cO_{\mathcal{F}} \right)= \mathfrak{b}_i^{[\mathcal{F}:F_i]}$, and  \[
        \Nm_{\mathcal{F}/F_j}\left( \mathfrak{b}_i \cO_{\mathcal{F}} \right)= \Nm_{F_iF_j/F_j}\left(\mathfrak{b}_i\cO_{F_iF_j}\right)^{[\mathcal{F}:F_iF_j]} =\Nm_{F_i/F}\mathfrak{b}_i^{[\mathcal{F}:F_iF_j]}\cO_{F_j}
    \] for $j\neq i$,
    where $\Nm_{F_i/F}(\mathfrak{b}_i)$ is principal. Choose $\sigma \in \Gal(\mathcal{F}/F)$ such that $\sigma|_{F_i}$ is nontrivial. Then \begin{align*}   \Nm_{\mathcal{F}/F}\left(\mathfrak{a}_i \sigma(\mathfrak{a}_i^{-1}) \cO_{\mathcal{F}}\right) = &\Nm_{F_i/F}\left(\mathfrak{a}_i\sigma(\mathfrak{a}_i^{-1})\right)^{[\mathcal{F}:F_i]} = \cO_F,  \\
    \left[\Nm_{\mathcal{F}/F_i} \left(\mathfrak{a}_i \sigma(\mathfrak{a}_i^{-1}) \cO_{\mathcal{F}}\right)\right] = &\left[\mathfrak{a}_i \sigma\left(\mathfrak{a}_i^{-1}\right)\right]^{[\mathcal{F}:F_i]} = [\mathfrak{a}_i]^{2[\mathcal{F}:F_i]} = c_i, \\
    \left[\Nm_{\mathcal{F}/F_j} \left(\mathfrak{a}_i \sigma(\mathfrak{a}_i^{-1}) \cO_{\mathcal{F}}\right)\right]  = &  [\cO_{F_j}] \text{ for }j\neq i.
    \end{align*}

    Note that the archimedean part $\mathbb{A}_{\mathcal{F}, \infty}^{\times} = \prod_{w| \infty} \mathbb{C}^\times$ and the 
    restriction of $\chi_0$ to $\prod_{w| \infty} \mathbb{C}^\times$ is trivial. For each $i=1,\dotsc, n$, the restriction of $\chi_i$ to $\prod_{w | \rho_i} \mathbb{C}^\times \subset \mathbb{A}_{\mathcal{F}}^\times$ surjects onto $\mathbb{R} / (\log \rho_{i,1}(u_i))\mathbb{Z} \subset G_i$ while the restriction of $\chi_j$ to  $\prod_{w | \rho_i} \mathbb{C}^\times \subset \mathbb{A}_{\mathcal{F}}^\times$ is trivial when $j\neq i$. 
\end{proof}

For the later application, we require the primes constructed by equidistribution to lie above rational primes that split completely in $F$. When $F/\mathbb Q$ is Galois, it suffices to work with $\chi$. In general, let $M$ be the compositum of $\mathcal{F}$ and the Galois closure of $F$. 
We instead consider the Hecke character $\chi\circ\Nm_{M/\mathcal F}$. Primes of $M$ of residue degree one then ensure the required splitting in $F$. Since these primes have density one among the primes of $M$, this restriction does not affect equidistribution. 

\begin{lemma}\label{lem:HeckeimageGalois}
    Let $\tilde{F}$ be the Galois closure of $F$ and $M$ be the compositum of $\mathcal{F}$ and $\tilde{F}$. Under the assumption that $F$ has narrow class number $1$ and $2$ is inert in $F$, the Hecke character $\chi\circ\Nm_{M/\mathcal{F}}: \mathbb{A}^\times_{M} \to C_{\mathfrak{m}} \times \left(\prod_{i=1}^n G_i\right)$ has image $\ker(C_{\mathfrak m} \to \Gal((M\cap F_{\mathfrak m})/F)) \times \left(\prod_{i=1}^n G_i\right)$, where $F_{\mathfrak m}$ denotes the ray class field of $\mathfrak{m}$. 
\end{lemma}
\begin{proof}
    Let $H := \ker(C_{\mathfrak{m}}\to \Gal(\mathcal{F}/F)) \times (\prod_{i=1}^n G_i)$. Its neutral connected component \[H^0 = \prod_{i=1}^n \mathbb{R}/(\log \rho_{i,1}(u_i))\mathbb{Z} \subset \prod_{i=1}^{n} G_i,\] and group of components \[H/H^0 = \ker(C_{\mathfrak{m}}\to \Gal(\mathcal{F}/F)) \times \prod_{i=1}^n \Cl(F_i).\] Let $j: \mathbb{A}_{\mathcal{F}}^\times \to \mathbb{A}_{M}^\times$ be the diagonal embedding, then $\chi\circ \Nm_{M/\mathcal{F}}\circ j(a) = \chi(a)^{[M:\mathcal{F}]}$ for all $a\in \mathbb{A}^\times_{\mathcal{F}}$. Since the image of $\chi$ is $H$ by \Cref{lem:Heckeimage} and $h\mapsto h^{[M:\mathcal{F}]}$ is surjective on $H^0$, it suffices to show the image of $\pi\circ \chi \circ \Nm_{M/\mathcal{F}} = (\pi_{\mathfrak{m}} \circ \Nm_{M/F}, \pi_1\circ \Nm_{M/F_1} , \dotsc, \pi_{n} \circ \Nm_{M/F_n})$ is $\ker(C_{\mathfrak m} \to \Gal((M\cap F_{\mathfrak m})/F)) \times \left(\prod_{i=1}^n \Cl(F_i)\right)$, where $\pi: H\to H/H^0$ and $\pi_i: \mathbb{A}_{F_i}^\times \to \Cl(F_i)$ are the natural maps. 

   The commutative diagram \[\begin{tikzcd}
	{\mathbb{A}_{M}^\times} & {\Gal(MF_{\mathfrak{m}}/M)} \\
	{\mathbb{A}_F^\times} & {\Gal(F_{\mathfrak{m}}/F)}
	\arrow[from=1-1, to=1-2]
	\arrow["{\Nm_{M/F}}"', from=1-1, to=2-1]
	\arrow["{\text{restriction}}", from=1-2, to=2-2]
	\arrow[from=2-1, to=2-2]
\end{tikzcd}\] shows that the image of $\pi_{\mathfrak{m}} \circ\Nm_{M/F}$ corresponds to $\Gal(F_{\mathfrak{m}}/ (M\cap F_{\mathfrak{m}})) \subset \Gal(F_{\mathfrak{m}}/F)$. 

Similarly, the image of $\pi_i \circ \Nm_{M/F_i}$ in $\Cl(F_i)$ corresponds to $\Gal(F_i^{\text{Hilb}} /(M\cap F_i^{\text{Hilb}}))\subset \Gal(F_i^{\text{Hilb}} /F_i)$, where $F_i^{\text{Hilb}}$ denotes the Hilbert class field of $F_i$. We claim that $M\cap F_i^{\text{Hilb}} = F_i$. 

For each $j=1,\dotsc,n$, choose $\rho_{j}': MF_{i}^{\text{Hilb}}\xhookrightarrow{}\mathbb{C}$ extending $\rho_j$, then complex conjugation induces $\sigma_j\in \Gal(MF_{i}^{\text{Hilb}}/F)$, i.e., $\rho_{j}'(\sigma_j(x)) = \overline{\rho_{j}'(x)}$ for all $x\in MF_{i}^{\text{Hilb}}$. Since $F$ is totally real, we have $\sigma_{j}|_{\tilde{F}} = \operatorname{id}|_{\tilde{F}}$. As $\Gal(\mathcal{F}/F)$ is abelian and $M = \mathcal{F} \tilde{F}$, it follows that $\sigma_{j}|_{M} \in Z(\Gal(M/F))$. When $j\neq i$, $\rho_j'(F_i)\not\subseteq\mathbb{R}$ implies that $\sigma_{j}|_{F_i} \in\Gal(F_i/F)$ is the nontrivial automorphism, which acts as inversion on $\Cl(F_i)$ by assumption that $h(F)= 1$, then conjugation by $\sigma_j$ acts as inversion on $\Gal(F_i^{\text{Hilb}}/F_i)$. Therefore, $g = \sigma_j|_{M\cap F_{i}^{\text{Hilb}}} g \sigma_{j}|_{M\cap F_{i}^{\text{Hilb}}}^{-1} = g^{-1}$ for any $g\in \Gal((M\cap F_{i}^{\text{Hilb}})/F_i)$. Since $h(F_i)$ is odd, we can conclude $\Gal((M\cap F_{i}^{\text{Hilb}})/F_i)$ is trivial. 

We have shown each $\pi_i \circ \Nm_{M/F_i}$ is surjective. Let \(c_i\in\Cl(F_i)\). By surjectivity of $\pi_i \circ \Nm_{M/F_i}$ and oddness of \(h(F_i)\), choose $x\in \mathbb{A}_M^\times$ such that $\pi_i (\Nm_{M/F_i} (x))^4 = c_i$. Let $j\neq i$ and set
\[
y=\frac{x\,\sigma_i(x)}
        {\sigma_j(x\,\sigma_i(x))}.
\] Then $(\chi_0\circ \Nm_{M/\mathcal F})(y)= \chi_0(1) = 1$. On \(\operatorname{Cl}(F_i)\), \(\sigma_i\) acts trivially and \(\sigma_j\) acts by inversion. Since $\sigma_i|_{M}, \sigma_j|_{M}\in Z(\Gal(M/F))$, we have \[\pi_i ( \Nm_{M/F_i}(y)) = \frac{\pi_i ( \Nm_{M/F_i}(x))^2}{\pi_i ( \Nm_{M/F_i}(x))^{-2}} = c_i.\] For $l\ne i$, \(\sigma_i\) acts by inversion on \(\operatorname{Cl}(F_l)\), so \[\pi_l ( \Nm_{M/F_l}(y)) = \frac{\pi_l ( \Nm_{M/F_l}(x))\pi_l ( \Nm_{M/F_l}(x))^{-1}}{\pi_l ( \Nm_{M/F_l}(\sigma_j x))\pi_l ( \Nm_{M/F_l}(\sigma_j x))^{-1}} = 1. \]
\end{proof}

\begin{proposition} \label{prop:equidistribution_final}
    Let $\tilde{F}$ be the Galois closure of $F$ and $M$ be the compositum of $\mathcal{F}$ and $\tilde{F}$.
    Let $\tau: \{\text{prime ideals of } M\} \to \mathbb{A}_{M}^\times$ that takes a prime ideal $\mathfrak{p}$ to the idele having component $1$ at all $\mathfrak{v}$ except $\mathfrak{p}$, at which it has component $\pi_{\fp}^{-1}$ where $\pi_{\fp}$ is a prime element in $M_{\fp}^\times$. Under the assumption that $F$ has narrow class number $1$ and $2$ is inert in $F$, the set of prime ideals of $M$ is $(\chi\circ \Nm_{M/\mathcal{F}}\circ \tau)$-equidistributed in $\ker(C_{\mathfrak m} \to \Gal((M\cap F_{\mathfrak{m}})/F)) \times \left(\prod_{i=1}^n G_i\right)$. 
    In particular, fix a fractional $\mathcal O_{F_i}$-ideal $\mathfrak a_i$ with $\Nm_{F_i/F}(\mathfrak a_i)=\mathcal O_F$ for each $i = 1, \dotsc, n$ and let $\mathcal P$ consist of the prime ideals $\mathfrak P$ of $M$ for which $\Nm_{M/F}\mathfrak P=(\lambda$) is a prime ideal with a totally positive generator $\lambda$ satisfying $\lambda\equiv-1\pmod{\mathfrak m_0}$ and $\left[\Nm_{M/F_i}\mathfrak P\right]=[\mathfrak a_i]^{-1}$ in $\Cl(F_i)$ for every $i$. Then $\mathcal P$ has positive density among the primes of $M$. 
    For each $\mathfrak P\in\mathcal P$, we can choose $b_i\in F_i^\times$ such that $\mathfrak a_i\Nm_{M/F_i}\mathfrak P=(b_i)$ and $\Nm_{F_i/F}(b_i)=\lambda$. Then\[
\left(
\frac{1}{2}\log
\frac{\rho_{i,1}(b_i)}{\rho_{i,1}(b_i')}
\pmod{\log \rho_{i,1}(u_i)\mathbb Z}
\right)_{i=1}^{n}
\]
are well defined and equidistributed in $\prod_{i=1}^n \mathbb{R}/(\log \rho_{i,1} (u_i)) \mathbb Z$.
\end{proposition}
\begin{proof}
    Since $\chi((1)_{\fp \nmid \infty}, (z)_{\fp |\infty})$ is identity in $C_{\mathfrak{m}} \times (\prod_{i=1}^{n}G_i)$ for any $z\in \mathbb{C}^\times$, we have $\chi(\mathbb{A}_{\mathcal{F}}^1) = \chi(\mathbb{A}_{\mathcal{F}}^{\times})$, then Hecke's equidistribution \cite{MR1282723}*{\MakeUppercase{\romannumeral 15}, \S5} follows from \Cref{lem:HeckeimageGalois}. 

    Pick any totally positive $a \in F$ with $a\equiv -1\pmod{\mathfrak{m}_0}$. For an ideal $\mathfrak{b}$ relatively prime to $\mathfrak{m}_0$, we have $[\mathfrak{b}] = [(a)]$ in $C_{\mathfrak{m}}$ if and only if $\mathfrak{b} = (b)$ for some totally positive $b\in F$ with $b\equiv -1 \pmod{\mathfrak{m}_0}$. Since $(-a) = (a)$ as ideals and $-a\equiv 1\pmod{\mathfrak{m}_0}$, and there are $n-1$ (which is even)  real places in $F$ that are nonsplit in $F_i$, we have $[(a)] \in \ker(C_{\mathfrak{m}} \to \Gal(F_i/F))$ for every $i =1,\dotsc, n$. Similarly, since $\tilde{F} \cap F_{\mathfrak{m}}$ is totally real, we have $[(a)]\in \ker(C_{\mathfrak m} \to \Gal((\tilde{F}\cap F_{\mathfrak m})/F))$. Since $\mathcal{F}$ and $\tilde{F}$ are linearly disjoint, we have $M\cap F_{\mathfrak{m}} = \mathcal{F}(\tilde{F} \cap F_{\mathfrak{m}}) = F_1\cdots F_n (\tilde{F}\cap F_{\mathfrak{m}})$. It follows that $[(a)]\in \ker(C_{\mathfrak{m}}\to \Gal((M\cap F_{\mathfrak m})/F))$.  
    
    For $\mathfrak{P} \in \mathcal{P}$, we have \[\chi_i\circ\Nm_{M/\mathcal{F}}\left(\tau(\mathfrak{P})\right) = \left[\left(\Nm_{M/F_i}\left(\mathfrak{P}^{-1}\right), 0\right)\right] = \left[\left(\mathfrak{a}_i(b_i^{-1}), 0\right)\right] =\left[\left(\mathfrak{a}_i, \frac{1}{2} \log \frac{\rho_{i,1}(b_i)}{\rho_{i,1}(b_i')}\right)\right]. \]
\end{proof}

\subsection{The real points in Hecke orbits} \label{sec:realptsHecke}
In \Cref{lem:realHecke}, we described the real points in a non-CM Hecke orbit. We now give explicit formulas for the cases needed below. 

Assume $2$ is inert in $F$. Let $\mathfrak{v} \nmid 2$ be a prime of $F$ that %splits completely in the Hilbert class field of $F(\sqrt{-\epsilon})$, then $\mathfrak{v}$ 
splits into principal ideals in $F(\sqrt{-\epsilon})$, and  choose a generator $b \in \cO_{F(\sqrt{-\epsilon})}$ 
whose norm is totally positive, such that $\mathfrak{v} \cO_{F(\sqrt{-\epsilon})} = (bb')$.
\begin{lemma} \label{lem:realHecketotsplit}
Let $\alpha \in U(\epsilon)$ as defined in \eqref{eq:Ueps} and write $\alpha = \beta \mu \beta^{-1}$ for some $\beta \in B^\times$. The corresponding geodesic $Z_{\alpha} = \beta\cdot Z_{\mu}$.
Let $\varphi(\beta\cdot iy)$ be non-CM. The real geometric points of $T_{\mathfrak v}(\varphi(\beta\cdot iy))$, each counted once, are
\[
\varphi\left(\beta\cdot iy \rho\left(\frac{b}{b'}\right)\right)
\quad\text{and}\quad
\varphi\left(\beta\cdot iy \rho\left(\frac{b'}{b}\right)\right).
\]
\end{lemma}
\begin{proof}
Write $z = \beta\cdot iy \in Z_{\alpha}$. Recall that the Hecke orbit of $[z,1]$ generated by the operator $T_{\mathfrak v}$ is identified with the homothety classes of $\cO_{F_{\mathfrak{v}}}$-lattices in $F_{\mathfrak{v}}^2$ via
\[
 B_\mathfrak{v}^\times/(F_\mathfrak{v}^\times \mathcal{O}_\mathfrak{v}^\times)
 \longrightarrow \Sh(\mathbb C),\qquad
 [u_\mathfrak{v}]\longmapsto [z,u_\mathfrak{v}].
\]
Write $\gamma,\gamma'\in B^\times$ for the images of $b,b'$ under the chosen embedding $\cO_F[\sqrt{-\epsilon}]\hookrightarrow \cO$ that takes $\sqrt{-\epsilon}$ to $\alpha$, and $\gamma_{\mathfrak{v}}, \gamma_{\mathfrak{v}}'$ for the images in $\cO_{\mathfrak{v}} \simeq M_2(\cO_{F_{\mathfrak{v}}})$. 
Since $\det(\gamma_{\mathfrak{v}}) = \det(\gamma'_{\mathfrak{v}}) = bb'$ generates $\mathfrak{v}$ and $\gamma,\gamma' \in \cO_{\mathfrak{w}}^\times$ for every finite place $\mathfrak w\neq \mathfrak v$, we have $[z,\gamma], [z,\gamma'] \in T_{\mathfrak{v}}([z,1])$. The two points are distinct as $[z,1]$ is non-CM. 
Since $\alpha\in \cO^\times$ stabilizes the lattice $\cO_{F_{\mathfrak{v}}}^2$ and $\gamma,\gamma'\in \cO_F[\alpha]$ commute with $\alpha$, the two points $[z,\gamma], [z,\gamma']$ are fixed by $\alpha$ and correspond to the two real points in \Cref{lem:realHecke}.  

It remains to compute their positions. We have $[z, \gamma] = [\gamma^{-1}z, 1], \, [z,\gamma'] = [\gamma'^{-1}z, 1]$.
At the real place, the chosen embedding $\cO_F[\sqrt{-\epsilon}]\xhookrightarrow{}\cO$ gives
\[
\gamma= \beta
\begin{pmatrix}\rho(b)&0\\0&\rho(b')\end{pmatrix}\beta^{-1},
\qquad
\gamma'= \beta
\begin{pmatrix}\rho(b')&0\\0&\rho(b)\end{pmatrix} \beta^{-1}.
\]
Applying $\gamma^{-1},(\gamma')^{-1}$ to $\beta\cdot iy$ proves the assertion.
\end{proof}

\begin{rem}
    If $\mathfrak{v}$ splits in $F(\sqrt{-\epsilon})$ but the primes above $\mathfrak{v}$ are not principal, \Cref{lem:realHecke} still gives exactly two real geometric points in $T_\mathfrak{v}(P)$ for a real non-CM point $P$. These points, however, need not lie on the same geodesic image as $P$.
\end{rem}

\begin{lemma} \label{lem:realHeckeorbitmod2}
Let $\alpha \in U(\epsilon)$ as defined in \eqref{eq:Ueps} and write $\alpha = \beta \mu \beta^{-1}$ for some $\beta \in B^\times$. The corresponding geodesic $Z_{\alpha} = \beta\cdot Z_{\mu}$. Let $\varphi(\beta\cdot iy)$ be non-CM. For every integer $n\geq 0$, the real geometric points of $T_{\mathfrak v}^n(\varphi(\beta\cdot iy))$ are precisely the distinct points
\[\varphi\left(\beta\cdot iy\,\rho\left(\frac{b}{b'}\right)^{n-2j}
\right),\qquad 0\leq j\leq n.\]  More precisely, modulo $2$, the real part of $T_{\mathfrak v}^n(\varphi(\beta\cdot iy))$ is
\begin{equation} \label{eq:realHecke}
\sum_{j=0}^n\binom{n}{j}\left[\varphi\left(\beta\cdot iy\,\rho\left(\frac{b}{b'}\right)^{n-2j}\right)\right].
\end{equation}
\end{lemma}
\begin{proof}
    Since the Hecke correspondences are defined over $F$, they commute with complex conjugation. Thus, among Hecke paths with real endpoints, those having a nonreal intermediate point occur in conjugate pairs with equal multiplicities. Their total contribution is therefore even, so modulo $2$ one may count only paths consisting entirely of real points. 

    The same argument in the proof of \Cref{lem:realHecketotsplit} applies at exact distance $m\ge1$ in the $\mathfrak v$-tree. Its two real vertices are represented by $\gamma^m$ and $(\gamma')^m$.
In particular, this describes the exact-distance-$m$ correspondence; an iterated operator $T_{\mathfrak v}^{\,m}$ also counts paths that backtrack.
\end{proof}

\begin{rem}  If instead $\mathfrak v$ is inert in $F(\sqrt{-\epsilon})$, the argument in the proof implies that the real part of $T_{\mathfrak v}^n(\varphi(\beta\cdot iy))$ is supported at $\varphi(\beta\cdot iy)$ and has even multiplicity for every $n\geq 1$ (zero multiplicity if $n$ is odd). 
\end{rem}

\begin{lemma} \label{lem:realHeckeram}
Assume $2$ is inert in $F$ and denote the unique dyadic prime of $F$ by $\fp_2$. Let $\alpha \in U(\epsilon)$ as defined in \eqref{eq:Ueps} and write $\alpha = \beta \mu \beta^{-1}$ for some $\beta \in B^\times$. The corresponding geodesic $Z_{\alpha} = \beta\cdot Z_{\mu}$.
Let $\varphi(\beta\cdot iy)$ be non-CM. The unique real geometric point of $T_{\mathfrak{p}_2}(\varphi(\beta\cdot iy))$ is
\[
\varphi\left(\beta\cdot iy \rho(u)\right).
\] In particular, $T_{\fp_2}$ induces a translation on $\varphi(Z_\alpha)$ in the first case of \Cref{lem:geodesicstablizer} and a reflection on $\varphi(Z_{\alpha})$ in the second case of \Cref{lem:geodesicstablizer}.
\end{lemma}
\begin{proof}
The assumption implies that  $\mathfrak p_2$ ramifies in $F(\sqrt{-\epsilon})$ and $\cO_{F}[\sqrt{-\epsilon}]$ is the maximal order in $F(\sqrt{-\epsilon})$. The Hecke orbit of the real non-CM point $P$ generated by $T_{\mathfrak{p}_2}$ has exactly one real point other than $P$. As $h(F(\sqrt{-\epsilon}))$ is odd and $\fp_2$ ramifies, the prime ideal of $F(\sqrt{-\epsilon})$ above $\mathfrak p_2$ is principal. Let $b_2$ be a generator, then $\frac{b_2}{b_2'}$ is a norm-one unit. Since $P$ is non-CM, we have $P\notin \operatorname{Supp}T_{\mathfrak{p}_2}(P)$, and the unique real point of $T_{\mathfrak{p}_2}(P)$ is $R(P)$, where $R$ denotes $\varphi(\beta\cdot iy)\mapsto \varphi(\beta\cdot i \rho(u) y)$ on the circle $\varphi(\beta\cdot Z_{\mu})$. 
\end{proof}

Let $R$ denote the involution on $\Sh_{\rho}(\bR)$ induced by $T_{\fp_2}$ described in \Cref{lem:realHeckeram}, given on each geodesic image by $R\bigl(\varphi(\beta\cdot iy)\bigr)= \varphi(\beta\cdot i\rho(u)y)$.
The two real CM points associated with $F(\sqrt{-\lambda})$ are exchanged by $R$, i.e., they are related by the Hecke correspondence $T_{\mathfrak p_2}$.

To prescribe whether \(f\) has the same or opposite signs at these two points, we consider
\begin{equation} \label{eq:oddzero}
\Sigma(f)=
\{x\in\mathrm{Sh}_{\rho}(\mathbb R):
\operatorname{ord}_x(f)\text{ is odd}\},
\end{equation}
the set across which $f$ changes sign. The condition we need is $R(\Sigma(f))\ne\Sigma(f)$. Indeed, $x\mapsto f(x)f(R(x))$ changes sign across a point $x\in\Sigma(f)\setminus R(\Sigma(f)) \cup R(\Sigma(f)) \backslash \Sigma(f)$. Consequently, there are nonempty open sets on which \(f(x)\) and \(f(R(x))\) have the same sign, and others on which they have opposite signs. Equidistribution will then allow us to place the pair of real CM points in either type of region.

The following lemma shows that, under the stated conditions on the primes $\mathfrak{l},\mathfrak{m}$, the construction of \Cref{lem:principal} using Hecke operators $T_{\mathfrak{l}, T_{\mathfrak{m}}}$ preserves this failure of invariance under $R$.

\begin{lemma}\label{lem:equidistribution}
Assume $2$ is inert in $F$ and denote the unique dyadic prime of $F$ by $\fp_2$. Fix a real embedding $\rho: F\xhookrightarrow{} \mathbb{R}$. 
Suppose $P$ is a non-CM closed point on $\Sh$ whose set of real geometric points is not invariant under $T_{\fp_2}$ (in particular, it is nonempty). Let \(\mathfrak l\) and \(\mathfrak m\) be odd primes (possibly $\mathfrak l=\mathfrak m$) unramified in \(F(\sqrt{-\epsilon})\).
Let
\[
D_{\mathfrak l,\mathfrak m}(P)=\chi_{\mathfrak m}(T_{\mathfrak m})\bigl(T_{\mathfrak l}-(N\mathfrak l+1)\bigr)P=(f)
\]
be the principal divisor of \Cref{lem:principal}.
Suppose that $\mathfrak l$ splits in $F(\sqrt{-\epsilon})$ and that $\mathfrak m$ splits in $F(\sqrt{-\epsilon})$ or $\chi_{\mathfrak m}(0)$ is odd.
Then the set $\Sigma(f)$ of real points having odd order in $(f)$ as defined in \eqref{eq:oddzero} is nonempty and is not invariant under $T_{\fp_2}$.
\end{lemma}

\begin{proof}
Consider the $\mathbb F_2$-vector space of finitely supported formal linear combinations of real non-CM points \begin{equation}\label{eq:F2vsp}
\bigoplus_{\substack{x\in\Sh_\rho(\mathbb R)\\
        x\text{ non-CM}}}
\mathbb F_2\cdot x.
\end{equation} As in the proof of \Cref{lem:realHeckeorbitmod2}, we can define the Hecke actions on this space compatible with compositions. The formula for $T_{\mathfrak{v}}^n$ on one real point is given by \eqref{eq:realHecke} when $\mathfrak{v}$ splits into principal ideals in $F(\sqrt{-\epsilon})$, and $T_{\mathfrak{v}}$ acts as zero when $\mathfrak{v}$ is inert.
The induced Hecke actions commute with each other.

We claim that every monic integer polynomial $\chi$ of degree $n\geq 1$ in a split-prime Hecke operator $T_{\mathfrak v}$ acts injectively on this space. Let $x_1 + \dotsc +x_r$ be a nonzero vector with $x_1, \dotsc, x_r\in\Sh_{\rho}(\bR)$ distinct real non-CM points. As in \Cref{lem:realHecke}, the real points in the Hecke orbit of $x_1$ form a bi-infinite geodesic. Index its vertices by $\mathbb Z$, and let $k_0 \geq 0$ be the largest index in the intersection of $\{x_1, \dotsc, x_r\}$ with this orbit.  The vertex indexed by $k_0+n$ has coefficient one in $\chi(T_{\mathfrak{v}})(x_1+\cdots +x_r)$.

Since $\mathfrak l$ splits, $T_{\mathfrak l}-(N\mathfrak l+1)$ induces an injective action on \eqref{eq:F2vsp}.
If $\mathfrak m$ splits, the claim also applies to $\chi_{\mathfrak m}(T_{\mathfrak m})$. If $\mathfrak m$ is inert, this factor acts as multiplication by $\chi_{\mathfrak m}(0)$, hence as the identity under the assumed parity condition.
Thus the operator $D_{\mathfrak l,\mathfrak m}$ acts injectively. The argument in the proof of \Cref{lem:realHeckeorbitmod2} applies to nonreal starting points in a divisor invariant under complex conjugation. The difference of the real geometric points in $P$ and $T_{\fp_2}(P)$ is nonzero in \eqref{eq:F2vsp} by hypothesis; its image under $D_{\mathfrak{l}, \mathfrak{m}}$ is therefore nonzero as well. Since $D_{\mathfrak l, \mathfrak m}$ commutes with $T_{\fp_2}$, we conclude that $\Sigma(f)$ is not invariant under $T_{\fp_2}$.
\end{proof}
\begin{rem}
In particular, one may take $\mathfrak l=\mathfrak m$ to be any odd prime split in  $F(\sqrt{-\epsilon})$. No parity condition on $\chi_{\mathfrak m}(0)$ is required. The resulting set $\Sigma(f)$ satisfies the hypotheses on the real set in \Cref{lem:equidistribution}.
\end{rem}

We now combine the preceding analysis with the equidistribution result of \Cref{prop:equidistribution_final}. 

\begin{proposition} \label{prop:equidistribution}
    Let $S = \{\fq_1, \dotsc, \fq_r\}$ be a finite set of odd prime ideals of $F$. Let $I \subseteq \{1,2,\dotsc, [F:\bQ]\}$ with a partition $I = I_+ \sqcup I_{-}$.
    For each $i\in I$, let $R_i$ denote the involution on $\Sh_{\rho_i}(\mathbb{R})$ induced by $T_{\fp_2}$ as in \Cref{lem:realHeckeram} and let $\Sigma_i \subset \Sh_{\rho_i}(\mathbb{R})_{\text{non-CM}}$ be a nonempty finite subset not invariant under $R_i$. Suppose $\Sigma_i\cap C$ has even cardinality for every connected component $C\subset\operatorname{Sh}_{\rho_i}(\mathbb R)$ and label the open segments of $\Sh_{\rho_i}(\mathbb{R})$ alternately by $+$ and $-$. There exists a prime ideal $\fq$ of $F$ generated by some totally positive $\lambda\in\cO_F$ satisfying the following: \begin{enumerate}
        \item $-\lambda$ is a nonzero square modulo $8\fq_1\dotsc\fq_r$; 
        \item the real CM points $\varphi_i(z_{i,1}), \varphi_{i}(z_{i,2})$ lie in open segments with opposite labels for each  $i\in I_{-}$ and same label for each $i\in I_{+}$;
        \item $\fq$ lies above a rational prime that is totally split in $F$. 
    \end{enumerate}
\end{proposition}
\begin{proof}
    For each $i$, define $U_i \subset \Sh_{\rho_i}(\mathbb{R})$ by \[U_i = \begin{cases}
        (\Sh_{\rho_i}(\mathbb{R})_+ \cap R_i(\Sh_{\rho_i}(\mathbb{R})_+) ) \cup(\Sh_{\rho_i}(\mathbb{R})_- \cap R_i(\Sh_{\rho_i}(\mathbb{R})_-) ), & i\in I_{+}, \\
        (\Sh_{\rho_i}(\mathbb{R})_+ \cap R_i(\Sh_{\rho_i}(\mathbb{R})_-) ) \cup(\Sh_{\rho_i}(\mathbb{R})_- \cap R_i(\Sh_{\rho_i}(\mathbb{R})_+) ), & i\in I_{-}.
    \end{cases}\]
    Choose $\alpha_i\in U(\epsilon_i)$ such that $\varphi_i(Z_{\alpha_i}) \cap \Sigma_i$ is not invariant under $R_i$. Then $\varphi_i(Z_{\alpha_i}) \cap U_i$ is nonempty open set invariant under $R_i$. The image of $Z_{\alpha_i} \cap \varphi_i^{-1}(U_i)$ under $Z_{\alpha_i} \to \mathbb{R}/(\log \rho_{i,1}(u_i)\mathbb{Z}), \beta_i\cdot iy \mapsto \log y$ is nonempty open and the result follows from equidistribution  \Cref{prop:equidistribution_final}. We may assume $\mathfrak{q}$ lies above a rational prime that is totally split in $F$ because a density one set of primes in $M = \mathcal{F}\tilde{F}$ has degree one, which is above a rational prime that is totally split in $\tilde{F}$, and hence in $F$.
\end{proof}

\section{Proof of main theorem} \label{sec:pf}

Let $\Sh$ be the canonical model of the Shimura curve defined over $\rho(F)\subset \mathbb{C}$. Since the quaternion algebra $B$ is unramified at all finite primes, by \cite{MR772569}*{pp. 508-509}, the coarse moduli space of the integral canonical model is smooth.   
Assume $2$ is inert in $F$. Let $S'$ be any finite set of rational primes containing primes ramified in $F$. Let $S$ be the set of prime ideals of $F$ above the primes in $S'$.

Let $P$ be an irreducible divisor on $\Sh$ over $F$. We may assume $P$ is non-CM.  Suppose for some real embeddings of $F$, the set of real geometric points of $P$ is not invariant under the involution on $\Sh_{\rho_i}(\mathbb{R})$ induced by $T_{\fp_2}$ as in \Cref{lem:realHeckeram}. This is automatic if degree of $P$ is odd. Let $\mathfrak l , \mathfrak m$ be odd places of $F$. Suppose $\mathfrak l, \mathfrak{m}$ split completely in $\mathcal{F} = F(\sqrt{-\epsilon_1}, \dotsc, \sqrt{-\epsilon_n})$, where $\epsilon_i$ is a unit of $F$ that is negative at $\rho_i$ and positive at the other real places. The divisor
$D_{\mathfrak l,\mathfrak m}(P)$ defined in \eqref{eq:principal_divisor} is principal. Let $f$ be its rational function such that the divisor of $f$ on the integral model is horizontal.

For a large enough totally positive prime $\lambda\in F$ with $-\lambda$ square modulo $4$, let $Z(\lambda)$ (resp. $Z(4\lambda)$) be the CM cycle corresponding to optimal embeddings $\mathcal{O}_{F(\sqrt{-\lambda})} \xhookrightarrow{} \mathcal{O}$  (resp. $\mathcal{O}_F[\sqrt{-\lambda}] \xhookrightarrow{} \mathcal{O}$), where $h_1 = h(F(\sqrt{-\lambda}))$ (resp. $h_2 = h(\cO_F[\sqrt{-\lambda}])$ ) is odd, and define $f(Z(\lambda)) \in F$ (resp. $f(Z(4\lambda))\in F$) as in \eqref{eq:number}.

By \Cref{prop:equidistribution}, there exists a totally positive splitting prime $\lambda$ of $F$ such that \begin{enumerate}
    \item $-\lambda$ is a square modulo $8$ and all primes in $S$;
    \item for an odd number of $i=1, \dotsc, [F:\bQ]$, $\rho_i( f(Z(\lambda))f(Z(4\lambda)))<0$.
\end{enumerate}
The first condition implies that 
\begin{equation} \label{eq:conditionS}
    \left(\frac{q}{-\lambda}\right) = \left(\frac{-\lambda}{q}\right)=1 \text{ for any totally positive odd prime } q\in \cO_F \text{ with } (q) \in S.
\end{equation}

If $\operatorname{Supp}(\mathcal{Z}(\lambda) + \mathcal{Z}(4\lambda))_{k} \bigcap \operatorname{Supp}(\mathcal{D}_{\mathfrak{l}, \mathfrak{m}})_{k} \neq\emptyset$, where $k = \cO_F/\lambda \cO_F$, then $\lambda$ is a desired supersingular prime. Note that $(\lambda)\notin S$ by \eqref{eq:conditionS}.

Otherwise, we have $v_{\lambda}(f(Z(\lambda))f(Z(4\lambda))) = 0$. By \Cref{lem:pairwoaut,lem:pairingwithauto}, $f(Z(\lambda)) f(Z(4\lambda))$ is a nonzero square modulo $\lambda$. Recall that $-\lambda$ is totally negative and $f(Z(\lambda))f(Z(4\lambda))$ is negative for an odd number of real places. Since $-\lambda$ is a square modulo $8$, reciprocity law implies that there is an odd prime $\fp$ with $v_\fp(f(Z(\lambda))f(Z(4\lambda)))$ odd such that $\left(\frac{-\lambda}{\fp}\right) = -1$. In particular, $\fp \notin S$ by \eqref{eq:conditionS}. 

In either case, we have constructed a prime outside $S$ at which the Hecke orbit of a Galois conjugate of the given abelian variety meets a CM cycle whose points have supersingular reduction. Since supersingularity is invariant under isogeny, this gives a new supersingular prime for the given abelian variety.

\section{A lower bound under GRH for Hecke L-functions} \label{sec:lowerbd}

In the proof of \Cref{thm:main}, given a finite set $S$ of primes of $F$, we construct an auxiliary prime $(\lambda)$ such that the CM cycle $Z(\lambda)+Z(4\lambda)$ meets a Hecke translate of $P$ at some prime $\fp$ of $F$. The CM points on this cycle have supersingular reduction at $\fp$ and $\mu$-ordinary reduction at every prime in $S$. In particular, $\fp\notin S$, and $A$ has supersingular reduction at some prime above $\fp$.
Following Elkies \cite{MR1144318}*{pp.~128--129}, we make this argument quantitative. For a large parameter $T$, let $S$ consist of all primes of $F$ of norm $\ll T^2$ lying below a supersingular prime of $A$. We consider all admissible auxiliary primes $(\lambda)$ with $T/2<N(\lambda)\leq T$. If $S$ is too small to give the desired lower bound, then under GRH there are sufficiently many such auxiliary primes.
The choice of the cutoff $\ll T^2$ allows us to bound the number of auxiliary primes $(\lambda)$ giving rise to the same supersingular prime, while height estimates for CM points control the norms of the resulting supersingular prime.

\begin{theorem}
Assume all the hypotheses of Theorem~1.1 and GRH for the Hecke $L$-functions. Let $F_A$ be a finite extension of $F$ such that $A$ is defined over $F_A$ and $\pi_A(X)$ count the primes of $F_A$ of absolute norm at most $X$ at which $A$ has supersingular reduction. Then
\[
    \liminf_{X\to\infty}\frac{\pi_A(X)}{\log\log X}
    \geq \frac{1}{\log 2}.
\]
\end{theorem}

\begin{proof}
Fix $0<\epsilon<\delta<1/2$. For each sufficiently large $X$, write $\log X  = T^{1/2+\epsilon}$.

The abelian variety $A$ gives a closed point $P$ on $\Sh$. If $P$ is CM, the result follows immediately from the Shimura–Taniyama formula and the Chebotarev density theorem. Assume $P$ is non-CM and fix the principal divisor $D=\operatorname{div}(f)$ as in \S\ref{sec:pf}. Let $S$ be the set of primes of $F$ of norm at most $4^{[F:\mathbb Q]}T^2$ lying below a prime of supersingular reduction of $A$, excluding a fixed set of exceptional primes. Write $r=|S|$. 
If $r\geq (\tfrac12-\delta)\log T/\log 2$, then
\[
    \pi_A(X)\geq \pi_A((4^{[F:\mathbb Q]}T^2)^{[F_A:F]})\geq r,
\]
since $(4^{[F:\mathbb Q]}T^2)^{[F_A:F]}\leq X$ for sufficiently large $X$.

Otherwise, under GRH, the estimate in \S\ref{sec:auxprimes} gives a lower bound on the number of auxiliary primes $(\lambda)$ satisfying the required conditions, uniformly as the set $S$ varies. More precisely, \Cref{cor:auxiliary-primes} gives $\gg_{P,\delta}T^{1/2+\delta}/\log T$ auxiliary primes $(\lambda)$ with $T/2<N(\lambda)\leq T$, such that for each of them, the argument of \S\ref{sec:pf} produces a prime $\mathfrak p$ outside $S$ at which $Z(\lambda)+Z(4\lambda)$ meets $\operatorname{Supp}(D)$ and the corresponding CM points have supersingular reduction. In particular, $N\mathfrak p>4^{[F:\mathbb Q]}T^2$, and $v_{\fp}(f(Z(\lambda))f(Z(4\lambda)))\neq 0$. The height estimates in \S\ref{sec:htest} give \[\log  N\mathfrak p\ll_{P,\epsilon}T^{1/2+\epsilon/2}.\]
Thus $(\mathrm N\mathfrak p)^{[F_A:F]}\leq X$.

By \Cref{lem:CMint} in \S\ref{sec:CMint}, two distinct auxiliary primes cannot produce the same geometric intersection point at a prime $\fp$ with $N \fp > 4^{[F:\bQ]} T^2$. Since $D$ is fixed, each $\mathfrak p$ is
therefore produced by at most $O_P(1)$ auxiliary primes. Hence
\[
    \pi_A(X)\gg_{P,\delta}\frac{T^{1/2+\delta}}{\log T}.
\]
This grows faster than $\log T$, so in both cases
\[
    \pi_A(X)\geq\frac{1/2-\delta}{1/2+\epsilon}\frac{\log\log X}{\log 2}
\]
for every sufficiently large $X$. 
\end{proof}

\subsection{Height estimates for CM points} \label{sec:htest}

Let $\overline{\mathcal{L}}$ be the arithmetic Hodge bundle on the integral model of $\Sh$ constructed in \cite{MR3744857} extending the Hodge bundle $\mathcal{L} \in \Pic(\Sh)\otimes \bQ$. It defines a height $h_{\overline{\mathcal{L}}}$, and there exist constant $C_1, C_2 > 0$, independent of $Q \in \Sh(\overline{F})$, such that \begin{equation}h(f(Q)) < C_1 h_{\overline{\mathcal{L}}}(Q) +C_2,\end{equation} since $\mathcal{L}$ is ample. Here $h$ denotes the usual absolute logarithmic Weil height on $\mathbb{P}^1$. The system of Hodge bundles are compatible with pull-back maps and Hecke translations. If $p_1, p_2$ are the two projections of a Hecke correspondence on $\Sh$, then $p_1^*\mathcal{L} = p_2^*\mathcal{L}$. Thus, there is a constant $C_3 > 0$, independent of $Q \in \Sh(\overline{F})$, such that for all $Q'\in \operatorname{Supp}(T_{\fp_2}(Q))$, \begin{equation}\label{eq:htHecke}|h_{\overline{\mathcal{L}}}(Q) - h_{\overline{\mathcal{L}}}(Q')| < C_3.\end{equation}

Let $E = F(\sqrt{-\lambda})$ be a CM extension of $F$ and $Q\in \Sh(E^{\operatorname{ab}})$ be a CM point given by an embedding $\phi: E\xhookrightarrow{} B$. Suppose $\phi^{-1}(\cO) = \cO_E$. Then \cite{MR3744857}*{Theorem~1.6} gives \begin{equation} \label{eq:htavg}
    h_{\overline{\mathcal{L}}}(Q) = \frac{1}{2^{[F:\bQ]-1}}\sum_{\Phi} h_{\operatorname{Fal}}(E, \Phi) + \frac{1}{2}\log(\disc(F)), 
\end{equation} where the sum is over the $2^{[F:\bQ]}$ CM types of $E$, and $h_{\operatorname{Fal}}(E, \Phi)$ is the Faltings' height of any CM abelian variety with CM type $(\cO_E, \Phi)$. By \cite{MR3744855}*{proof of Corollary~3.3}, \begin{equation} \label{eq:htFaltings}
    \sum_{\Phi} h_{\operatorname{Fal}}(E, \Phi) = O_{\epsilon}(\disc(E)^\epsilon) = O_{\epsilon}(\Nm_{F/\bQ}(\lambda)^\epsilon).
\end{equation} For a totally positive prime $\lambda\in F$ with $-\lambda$ square modulo $4$, let $Z(\lambda)$ (resp. $Z(4\lambda)$) be the CM cycle corresponding to optimal embeddings $\mathcal{O}_{F(\sqrt{-\lambda})} \xhookrightarrow{} \mathcal{O}$  (resp. $\mathcal{O}_F[\sqrt{-\lambda}] \xhookrightarrow{} \mathcal{O}$). By \eqref{eq:htavg} and \eqref{eq:htFaltings}, we have $h_{\overline{\mathcal{L}}}(Q) = O_{\epsilon}(\Nm_{F/\bQ}(\lambda)^\epsilon)$ for $Q \in Z(\lambda)(\overline{F})$. Moreover, for $Q' \in Z(4\lambda)(\overline{F})$, we have $h_{\overline{\mathcal{L}}}(Q') = O_{\epsilon}(\Nm_{F/\bQ}(\lambda)^\epsilon)$ since $Q'\in \operatorname{Supp}(T_{\fp_2}(Q))$ for some $Q \in Z(\lambda)(\overline{F})$. 
The CM cycles have \begin{align}
    \deg Z(\lambda) = & h\left(F(\sqrt{-\lambda}) \right)  = O_{\epsilon}\left(\disc(F(\sqrt{-\lambda}))^{1/2 + \epsilon} \right);\\
    \deg Z(4\lambda) = & h\left(\cO_F[\sqrt{-\lambda}] \right)  \leq (2^{[F:\bQ]}+1) h\left(F(\sqrt{-\lambda}) \right) =O_{\epsilon}\left(\disc(F(\sqrt{-\lambda}))^{1/2 + \epsilon} \right),
\end{align}  where the estimates for the class number follows from \cite{MR1129315}*{Theorem~6.5}. Therefore, we can conclude that \begin{equation}
    h(f(Z(\lambda)) f(Z(4\lambda))) = O_{\epsilon}(\Nm_{F/\bQ}(\lambda)^{1/2+\epsilon}). 
\end{equation}

\subsection{Intersection of CM cycles} \label{sec:CMint}
Recall that each CM point in \(Z(\lambda)+Z(4\lambda)\) gives rise to a special endomorphism of norm \(\lambda\). The following lemma bounds the absolute norm of a prime $\fp$ at which two such points associated with distinct auxiliary primes $(\lambda)$ and $(\mu)$ have the same supersingular reduction.

\begin{lemma}  \label{lem:CMint}
Let $p$ be an odd rational prime that is unramified in $F$ and $\fp$ be a prime of $F$ above $p$. Let $\lambda,\mu\in\mathcal O_F$ be totally positive generators of distinct prime ideals. Suppose there exists a geometric point $x\in\mathscr{S}_{K_pK^p}(k)$, where $k\subset \overline{\mathbb{F}}_p$, such that $\cA_x$ is supersingular and there are special endomorphisms $u,v\in L(A_x)$ satisfying $Q'_F(u)=\lambda$ and $Q'_F(v)=\mu$.
Then there exists $t\in\mathcal O_F$ such that $t^2\equiv 4\lambda\mu\pmod{\mathfrak p}$ and $\sigma(t)^2<4\sigma(\lambda\mu)$ for every real embedding $\sigma:F\hookrightarrow \mathbb R$. In particular,
    \[
        \mathrm N\mathfrak p
        \leq 4^{[F:\mathbb Q]}
        \mathrm \Nm_{F/\bQ}(\lambda)\Nm_{F/\bQ}(\mu).
    \]
\end{lemma}

\begin{proof}
The special endomorphisms $u$ and $v$ are $F$-linearly independent, since otherwise $\mu/\lambda$ would be a square in $F$. Put $t=Q'_F(u+v)-Q'_F(u)-Q'_F(v)$. Since $L(\cA_x) \otimes_{\mathbb{Z}} W \xhookrightarrow{} \bm{L}_{\mathrm{cris},x} \simeq L\otimes_{\bZ} W$ and $L(\cA_x) \otimes_{\bZ} \bZ_{\ell} \xrightarrow{\sim}\bm{L}_{\ell,x}\simeq L\otimes_{\bZ}\bZ_\ell$ are $\cO_F$-linear isometric, we have $Q_F'(L(\cA_x)) \subseteq \cO_F$. 
For every real embedding $\sigma:F\hookrightarrow\mathbb R$, since $Q'_F$ is totally positive definite and $u,v$ are $F$-linearly independent, the Cauchy--Schwarz inequality gives
\[
    \sigma(t)^2<4\sigma(\lambda\mu).
\]
On the other hand, the de Rham realizations of $u$ and $v$  in the distinguished ternary quadratic subspace of $\bm{L}_{\mathrm{dR}, x} \simeq \bm{L}_{\mathrm{cris},x} \otimes_W k$ are both orthogonal to the isotropic line $\Fil^1 \bm{L}_{\mathrm{dR}, x}$. Since the restriction of the quadratic form to $(\Fil^1 \bm{L}_{\mathrm{dR}, x})^\perp$  in the ternary quadratic subspace over $k$ has rank one, we have
\[
    4\lambda\mu-t^2 \equiv 0 \pmod{\mathfrak p}.
\]
Taking norms gives
\[
    \mathrm{N}\mathfrak p
    \leq \mathrm{Nm}_{F/\mathbb Q}(4\lambda\mu-t^2)
    \leq 4^{[F:\mathbb Q]}
        \mathrm \Nm_{F/\bQ}(\lambda)\Nm_{F/\bQ}(\mu).
\]
\end{proof}

\subsection{Counting auxiliary primes} \label{sec:auxprimes}
Fix a finite set of exceptional primes of $F$ containing all primes above $2$ or above a rational prime ramified in $M$, where $M$ is the compositum of $F(\sqrt{-\epsilon_1}, \dotsc, \sqrt{-\epsilon_n})$ and the Galois closure of $F$ as defined in \S\ref{sec:equidis}. Let $S$ consist of $r$ further prime ideals $\mathfrak q$ of $F$ with $N\mathfrak q\le 4^{[F:\mathbb Q]}T^2$. 
Let $\mathfrak m'_0$ be $8$ times the product of the odd exceptional primes, and put
\[
  \mathfrak m_0=\mathfrak m'_0\prod_{\mathfrak q\in S}\mathfrak q,
  \qquad
  \mathfrak m'=\mathfrak m'_0\mathfrak m_\infty,
  \qquad
  \mathfrak m=\mathfrak m_0\mathfrak m_\infty,
\]
where $\mathfrak m_\infty$ is the product of all real places of $F$.
Let $A(T,S)$ count the distinct prime ideals $(\lambda)$ of $F$ with $T/2<N(\lambda)\leq T$ lying over rational primes that split completely in $F$, subject to the following conditions on a totally positive generator $\lambda$. We require $-\lambda$ to be a square unit modulo $\mathfrak m_0$ and $f(Z(\lambda))f(Z(4\lambda))$ has prescribed signs at the real embeddings as in \S\ref{sec:pf}. 

\begin{proposition}\label{prop:GRHestimate}
Assume GRH for the Hecke $L$-functions of $M$. There is a constant $c_P>0$, independent of $T$ and $S$, such that
\begin{equation}\label{eq:aux-rev-count}
 A(T,S)\ \ge\ c_P\,2^{-r}\frac{T}{\log T}
              -O_P\bigl((1+r)\sqrt T\log T\bigr).
\end{equation}
The implied constant depends only on the fixed data.
\end{proposition}

Before proving \Cref{prop:GRHestimate}, we record the following immediate consequence.

\begin{corollary}\label{cor:auxiliary-primes}
    Assume GRH for the Hecke $L$-functions of $M$. Fix $0<\delta<1/2$. For all sufficiently large $T$ and every $S$ satisfying
    \[
        |S|\leq\left(\frac12-\delta\right)\frac{\log T}{\log 2},
    \]
    we have
    \[
        A(T,S)\gg_P \frac{2^{-|S|}T}{\log T}
        \ge \frac{T^{1/2+\delta}}{\log T}.
    \]
\end{corollary}

Let $\chi' = (\pi_{\mathfrak m'}\circ \operatorname{Nm}_{\mathcal F/F},\,\chi_\infty)$ be the character of \eqref{eq:Heckecharacterfull} for the fixed modulus $\mathfrak m'$.
Let $H$ be the image of $\chi'\circ\operatorname{Nm}_{M/\mathcal F}$ as in \Cref{lem:HeckeimageGalois}. Given a continuous character $\xi: H\to S^1 =\{z\in \bC^\times : |z| = 1\}$, let $\psi_{\xi}$ be the Gr\"o\ss{}encharakter corresponding to the inverse of the Hecke character $\xi\circ \chi'\circ \Nm_{M/\cF}$, i.e., \begin{equation}\psi_\xi(\mathfrak P)=\xi(\chi'(\operatorname{Nm}_{M/\mathcal F}(\tau(\mathfrak P)))) \end{equation} for a prime ideal $\mathfrak P \nmid\mathfrak m_0'$, where \(\tau(\mathfrak P)\), as defined in \Cref{prop:equidistribution_final}, has component $\varpi_{\mathfrak P}^{-1}$ at $\mathfrak P$ for a choice of uniformizer $\varpi_{\mathfrak P}$ and \(1\) elsewhere. Note that $\psi_\xi=1$ exactly when $\xi=1$. Its conductor $\mathfrak{f}_{\psi_\xi}$ divides $\mathfrak m_0'\mathcal O_M$.

Let $\mathcal P(T,S)$ consist of the primes $\mathfrak P$ of $M$ of residue degree one and $N \mathfrak{P} \in (T/2,T]$, away from $\mathfrak m_0$, for which $-\lambda$ is a square modulo each $\mathfrak q\in S$. Here $(\lambda)=\operatorname{Nm}_{M/F}\mathfrak P$ and $\lambda$ is any totally positive generator. Such generators exist as $h_+(F) = 1$, and any two differ by a square unit. 

\begin{lemma}
    Assume GRH for the Hecke L-functions of $M$. For each fixed continuous character $\xi: H \to S^1$, \begin{equation}\label{eq:aux-rev-character}\sum_{\mathfrak P\in\mathcal P(T,S)}\psi_\xi(\mathfrak P)\log N\mathfrak P =\mathbf 1_{\xi=1}\frac{T}{2^{r+1}}+O_{M,\xi}\bigl((1+r)\sqrt T(\log T)^2\bigr).\end{equation} The constant implicit in the $O$-term is independent of $T$, $S$ and $r$.
\end{lemma}

\begin{proof}
    For $\mathfrak q\in S$, let $\kappa_{\mathfrak q}$ be the quadratic character of $C_{\mathfrak q\mathfrak m_\infty}$ given by \[\kappa_{\mathfrak q}([(a)])=\left(\frac{a}{\mathfrak q}\right)\] for totally positive $a$ with $v_{\mathfrak q}(a)=0$. Let $\eta_{\mathfrak q} = \kappa_{\fq}\circ \Nm_{M/F}$. Its finite conductor divides $\mathfrak q\mathcal O_M$, and it is trivial at every archimedean place, since $M$ is totally imaginary.

Let $\mathfrak P$ be a degree-one prime of $M$ with $T/2<N\mathfrak P\le T$ and $\mathfrak P\nmid\mathfrak m_0\mathcal O_M$.
The indicator of $\mathcal P(T,S)$ on this set of primes is \begin{equation} \label{eq:indicator}
    \mathbf 1_{\mathcal P(T,S)}(\mathfrak P) = 2^{-r}\prod_{\mathfrak q\in S} \left(1+\left(\frac{-1}{\mathfrak q}\right) \eta_{\mathfrak q}(\mathfrak P)\right).
\end{equation}
For $J\subseteq S$, let $\psi_{\xi,J}$ denote the character $\psi_\xi\prod_{\mathfrak q\in J}\eta_{\mathfrak q}$ whose conductor divides
$(\mathfrak m_0'\prod_{\mathfrak q\in J}\mathfrak q)\mathcal O_M$.
Multiplying the indicator \eqref{eq:indicator} by $\psi_\xi(\mathfrak P)$ and expanding gives
\begin{equation} \label{eq:indicator_expansion}
 \mathbf 1_{\mathcal P(T,S)}(\mathfrak P)\,\psi_\xi(\mathfrak P)
 =2^{-r}\sum_{J\subseteq S}
   \left(\prod_{\mathfrak q\in J}
          \left(\frac{-1}{\mathfrak q}\right)\right)
   \psi_{\xi,J}(\mathfrak P).
\end{equation}
The trivial character occurs precisely for $(\xi,J)=(1,\emptyset)$, with coefficient $2^{-r}$.
Extend $\psi_{\xi, J}$ by zero at primes dividing its conductor $\mathfrak{f}_{\psi_{\xi, J}}$ and consider the Hecke L-function \[L(\psi_{\xi, J}, s) = \prod_{\fp} (1-\psi_{\xi, J}(\fp) N \fp^{-s})^{-1} = \sum_{n\geq 1} \lambda_{\psi_{\xi,J}}(n) n^{-s}\] for $\Re s > 1$. For each rational prime $p$ the Dirichlet coefficient is $\lambda_{\psi_{\xi,J}}(p)=\sum_{N\mathfrak P=p}\psi_{\xi,J}(\mathfrak P)$. 

Write $\Lambda_{\psi_{\xi,J}}(n)$ for the coefficient of $n^{-s}$ in $-L'(\psi_{\xi,J},s)/L(\psi_{\xi,J},s)$, with the derivative taken in $s$. For each rational prime $p$, \[
 \Lambda_{\psi_{\xi,J}}(p)
 =\lambda_{\psi_{\xi,J}}(p)\log p
 =\sum_{N\mathfrak P=p}\psi_{\xi,J}(\mathfrak P)\log N\mathfrak P .
\]
Under GRH for the Hecke L-functions of $M$, applying \cite{MR2061214}*{Theorem~5.15} to $L(\psi_{\xi,J},s)$ gives
\begin{equation} \label{eq:analyticNT}
 \sum_{\substack{p^k\le x\\ k\ge1}}\Lambda_{\psi_{\xi,J}}(p^k)
 =\mathbf 1_{(\xi,J)=(1,\emptyset)}\,x
  +O\!\left(\sqrt{x}\log x\,
       \log\!\bigl(x^{[M:\mathbb Q]}\mathfrak q(\psi_{\xi,J})\bigr)\right),
\end{equation}
where $p$ runs over rational primes and $\mathfrak q(\psi_{\xi,J})$ denotes the analytic conductor of $L(\psi_{\xi,J},s)$ in the notation of \cite{MR2061214}*{(5.7)}. On the right hand side, the coefficient of $x$ is the order of the pole at $s=1$ and by Hecke's theorem the only pole occurs for $\psi_{1,\emptyset}=1$, when the $L$-function is $\zeta_M(s)$.
By \cite{MR2061214}*{(5.26)}, $|\Lambda_{\psi_{\xi,J}}(p^k)|\le [M:\mathbb Q]\log p$, and hence
\[
 \sum_{\substack{p^k\le x\\ k\ge2}}|\Lambda_{\psi_{\xi,J}}(p^k)|
 \le [M:\mathbb Q]\sum_{p\le\sqrt{x}}
       \frac{\log x}{\log p}\log p
 \ll_M \sqrt{x}\log x,
\]
which is absorbed by the error term since
$\mathfrak q(\psi_{\xi,J})\ge1$. 

Since each quadratic character $\eta_{\mathfrak q}$ is trivial at archimedean places, the archimedean factors of $\psi_{\xi,J}$ depend only on $\xi$. Its conductor is $|\disc(M)|N\mathfrak f_{\psi_{\xi,J}}$.
Thus $N\mathfrak q\le 4^{[F:\mathbb Q]}T^2$  for $\mathfrak q \in J\subseteq S$ gives
\[
 \log\!\bigl(T^{[M:\mathbb Q]}\mathfrak q(\psi_{\xi,J})\bigr)
 \ll_{M,\xi} \log T+\sum_{\mathfrak q\in J}\log N\mathfrak q
 \ll_{M,\xi}(1+r)\log T.
\]
Subtracting \eqref{eq:analyticNT} at $T/2$ from \eqref{eq:analyticNT} at $T$ gives
\[
 \sum_{\substack{T/2<N\mathfrak P\le T\\ \deg\mathfrak P=1}}
   \psi_{\xi,J}(\mathfrak P)\log N\mathfrak P
 =\mathbf 1_{(\xi,J)=(1,\emptyset)}\,\frac T2
  +O_{M,\xi}\!\left((1+r)\sqrt T(\log T)^2\right).
\]
Omitting the primes dividing $\mathfrak m_0$ costs $O_M((1+r)\log T)$ for each $J$. The $2^r$ coefficients in \eqref{eq:indicator_expansion} have absolute value $2^{-r}$, so their absolute values sum to $1$. The total error is therefore $O_{M,\xi}((1+r)\sqrt T(\log T)^2)$, and the main term is $\mathbf 1_{\xi=1}T/2^{r+1}$.  
\end{proof}

\begin{proof}[Proof of \Cref{prop:GRHestimate}]
    The choices of open arcs on the geodesics in the proof of \Cref{prop:equidistribution}, together with the ideal classes and the ray class prescribing $\lambda\equiv-1\pmod{\mathfrak m'_0}$ in \Cref{prop:equidistribution_final}, define a nonempty open subset $U\subset H$ independent of $S$ and $T$. Let $\mu$ be a Haar measure on $H$. By Stone--Weierstrass theorem, there is a real-valued finite sum of characters $\sum_\xi c_\xi\xi$, $c_{\xi} \in \bC$, satisfying \[\sum_\xi c_\xi\xi\leq\mathbf 1_U,\qquad c_1=\int_H \, \sum_\xi c_\xi\xi\,d\mu>0.\]

Weight each prime $\mathfrak{P}\in \mathcal P(T,S)$ by $\sum_\xi c_\xi\xi(\chi'(\operatorname{Nm}_{M/\mathcal F}(\tau(\mathfrak P))))=\sum_\xi c_\xi\psi_\xi(\mathfrak P)$.
By \eqref{eq:aux-rev-character}, only the term with $\xi=1$ contributes to the main term. Since $\sum_\xi c_\xi\xi\leq\mathbf 1_U$, we obtain
\[
 \sum_{\substack{\mathfrak P\in\mathcal P(T,S)\\\chi'(\operatorname{Nm}_{M/\mathcal F}(\tau(\mathfrak P)))\in U}}\log N\mathfrak P
 \ \ge\ c_1\frac{T}{2^{r+1}}
       -O_P\bigl((1+r)\sqrt T(\log T)^2\bigr).
\]
For each such $\mathfrak P$, the ideal $\operatorname{Nm}_{M/F}\mathfrak P =(\lambda)$ is prime and has the same absolute norm as $\mathfrak P$, and the rational prime below $\mathfrak P$ splits completely in $F$. By the choice of $U$, this $(\lambda)$ is counted by $A(T,S)$. Each prime ideal in $F$ has at most $[M:F]$ prime ideals above in $M$, each of weight at most $\log T$. Dividing by $[M:F]\log T$ proves~\eqref{eq:aux-rev-count} with $c_P=c_1/(2[M:F])$.
\end{proof}

\section{Further remarks} \label{sec:otherfamilies}

\subsection{Basic reductions for related unitary PEL families}

Note that \Cref{thm:main} is formulated on the Shimura curve $\Sh \simeq \Sh_{K_0}(G_0, X)$ and $ G^{\ad}\simeq G_0 \simeq \Res_{F/\bQ} \PGL_{1,B}$. This formulation allows the result to be transferred to other Hodge type Shimura curves with the same adjoint Shimura datum.

A standard construction in the theory of quaternionic Shimura curves associates an auxiliary Shimura datum $(G', \cH^{\pm})$ of unitary PEL type to the quaternionic datum $(\widetilde{G}=\Res_{F/\bQ}\GL_{1,B}, \cH^{\pm})$, 
by choosing a quadratic CM extension $E/F$ and a nearby pair of CM types of $E$. Its adjoint Shimura datum is naturally identified with $(G_0, X)$.  Under our assumption that $B$ is unramified at every finite place, an embedding $E\xhookrightarrow{}B$ always exists. The associated PEL type Shimura curve parametrizes polarized abelian varieties of dimension $2[F:\mathbb Q]$, endowed with an $\cO_E$-action satisfying a trace condition on the Lie algebra and compatible with polarization, and a level structure (see for instance \cite{MR3744857}*{\S3}). 
The theorem implies that these abelian varieties have infinitely many basic reductions whenever their image in $\mathrm{Sh}$ satisfies the hypotheses of the theorem. 

Indeed, fix any sufficiently large rational prime $p$ and places $v'\mid v \mid p$ of $F' / F /\bQ$, where $F'$ denotes the reflex field of $(G', \cH^{\pm})$. Write $K_0=K_{0,p}K_0^p$ and choose a sufficiently small open normal subgroup $K_{1}^p \subset K_0^p$. Choose a hyperspecial subgroup $K'_p \subset G'(\bQ_p)$ compatible with $K_{0,p}\subset G_0(\bQ_p)$, and sufficiently small prime-to-$p$ level  $K'^{p}\subset G'(\bA_{f}^p)$ compatible with $K_{1}^p$. 
Let $\mathscr S_{K'_{p}K'^p}$ and $\mathscr S_{K_{0,p}K_1^p}$ denote the integral canonical models, and the coarse integral model $\mathscr S_{K_{0,p}K_0^p}:=\mathscr S_{K_{0,p}K_1^p}/(K_0^p / K_1^p)$.
All models are understood after base change to $\cO_{F'_{v'}}$.
Fix an embedding $F'_{v'}\hookrightarrow\overline{\mathbb Q}_p$. 
There is a commutative diagram
\[
\begin{tikzcd}[column sep=large, row sep=large]
  \operatorname{Sh}_{K'_{p}K'^p}(G',\cH^{\pm})
    (\overline{\mathbb Q}_p)
    \arrow[r, "\mathrm{red}"]
    \arrow[d, ""]
  &
  \mathscr S_{K'_{p}K'^p}(\overline{\mathbb F}_p)
    \arrow[r, ""]
    \arrow[d, ""]
  &
  B(G'_{\mathbb Q_p},\mu')
    \arrow[d, ""', "\sim"]
  \\
  \operatorname{Sh}_{K_{0,p}K_1^p}(G_0,X)
    (\overline{\mathbb Q}_p)
    \arrow[r, "\mathrm{red}"]
    \arrow[d, ""]
  &
  \mathscr S_{K_{0,p}K_1^p}(\overline{\mathbb F}_p)
    \arrow[r, ""]
    \arrow[d, ""]
  &
  B(G_{0,\mathbb Q_p},\mu_0)
    \arrow[d, equal]
  \\
  \operatorname{Sh}_{K_{0,p}K_0^p}(G_0,X)
    (\overline{\mathbb Q}_p)
    \arrow[r, "\mathrm{red}"]
  &
  \mathscr S_{K_{0,p}K_0^p}(\overline{\mathbb F}_p)
    \arrow[r, ""]
  &
  B(G_{0,\mathbb Q_p},\mu_0).
\end{tikzcd}
\]
Here $\mu_0$ (resp. $\mu'$) is the cocharacter attached to the Shimura datum and a point of the Shimura variety has basic reduction precisely when it maps to the unique basic class in $B(G_{0,\bQ_p}, \mu_0)$ (resp. $B(G'_{\bQ_p}, \mu')$). 

The morphism  $\mathscr S_{K'_{p}K'^p} \to \mathscr S_{K_{0,p}K_1^p}$ induced by $(G', \cH^{\pm}) \to (G_0, X)$ is supplied by Kisin's construction \cite{MR2669706}*{Theorem~3.4.10 and (3.4.11)}. The upper-right square commutes by the descent argument of \cite{MR4557079}*{Proposition~2.3.4 and \S2.3.5}, where the natural map $B(G'_{\bQ_p}, \mu')\to B(G_{0, \bQ_p},\mu_0)$ is a bijection preserving the partial ordering by \cite{MR1485921}*{\S6.5, (6.5.1)}.
Moreover, the map $\mathscr{S}_{K_{0,p}K_1^p}(\overline{\mathbb{F}}_p)\to B(G_{0,\bQ_p}, \mu_0)$ is invariant under prime-to-$p$ Hecke operators \cite{MR4557079}*{\S2.2, final paragraph, and
Proposition~2.3.4}; therefore it descends uniquely through the finite quotient.

\subsection{Supersingular reductions for some K3 surfaces}

We refer to \cite{MR3586372} for background on K3 surfaces.
Suppose that $n=[F:\bQ]\in\{3,5\}$. We construct a non-isotrivial family of polarized K3 surfaces over a nonempty open subset $U$ of a finite cover of $\Sh$. 
For a closed point $u\in U$ whose image in $\Sh$ is non-CM and satisfies the hypothesis of \Cref{thm:main}, the K3 surface $S_u$ over $u$ has geometric Picard rank $22-3n$, and supersingular reduction at infinitely many primes of $\kappa(u)$.

Let $\Lambda_{\mathrm{K3}}$ denote the K3 lattice. 
The quadratic space  $T : =\bigl(B^0,-\operatorname{Tr}_{F/\mathbb Q}Q_F\bigr)$ has signature $(2,3n-2)$. Since $3n<20$, \cite{bayerfluckiger2026k3surfacesrealcomplex}*{Theorem~8.1} gives an isometric embedding $T\hookrightarrow\Lambda_{\mathrm{K3},\mathbb Q}$. Set $T_{\mathbb Z}=T\cap\Lambda_{\mathrm{K3}}$ and $N=T^\perp\cap\Lambda_{\mathrm{K3}}$. 
These are primitive sublattices, and $N$ has signature $(1,21-3n)$.

Recall that $G_0 = \Res_{F/\bQ} \SO(B^0, Q_F)= \Res_{F/\bQ} \SO(B^0, -Q_F)$ and $X$ is identified with the space of oriented positive-definite $2$-planes in $B^0 \otimes_{F, \rho}\bR$ equipped with $-Q_F$. Under the isometric embedding $T\xhookrightarrow{}\Lambda_{K3, \bQ}$, a very general element in $X$ gives a Hodge structure of K3 type on $\Lambda_{\mathrm{K3}}$ with transcendental lattice $T_{\bZ}$. The surjectivity of the period map for K3 surfaces implies that there exists a K3 surface $S$ together with a Hodge isometry $H^2(S,\bZ) \simeq \Lambda_{\mathrm{K3}}$, under which $N\xhookrightarrow{} \operatorname{NS}(S)$.  
Since $N$ contains a class of positive square, $S$ is projective. Choose a primitive ample class $h\in N$ with $h^2 = 2d$, and set $L_h=h^\perp\cap\Lambda_{\mathrm{K3}}$.
Extending the action of $G_0$ trivially on $N_{\bQ}$ gives an embedding of Shimura data $(G_0,X)\hookrightarrow \bigl(\SO(L_{h,\bQ}),D_h\bigr)$, where $D_h$ is the space of oriented positive-definite $2$-planes in $L_h\otimes\bR$.
Choose a sufficiently small compact open subgroup $K_h\subset\SO(L_h\otimes\widehat{\bZ})$ acting trivially on $L_h^\vee/L_h$. Let $\mathcal M_{2d,K_h}$ be the fine moduli space of primitively polarized K3 surfaces of degree $2d$ with full level $K_h$ structure. The period map gives an open immersion \[\mathcal M_{2d,K_h}\hookrightarrow\Sh_{K_h}\bigl(\SO(L_{h,\bQ}),D_h\bigr)\] over $\bQ$; see \cite{MR2774304}*{Theorem~3.9.1} and \cite{MR3370622}*{Corollary~5.15}.
For a sufficiently small level $K_1\subset K_0$ compatible with $K_h$, the embedding of Shimura data induces a morphism $j:\operatorname{Sh}_{K_1}(G_0,X)\to \operatorname{Sh}_{K_h}\bigl(\SO(L_{h,\bQ}),D_h\bigr)_F$.
The inverse image $U=j^{-1}(\mathcal M_{2d,K_h,F})$ is nonempty, and  pulling back the universal family gives a non-isotrivial family of K3 surfaces over $U$.

Let $u\in U$ be a closed point whose image in $\Sh$ is non-CM and satisfies the hypotheses of \Cref{thm:main} and $S_u$ be the K3 surface over $u$. We have
 $H^2(S_u,\bQ)_{\mathrm{prim}}=T_{S_u,\bQ}\perp \left(\operatorname{NS}(S_{u,\overline{\kappa(u)}})_{\bQ}\cap h^\perp\right)$, where $\dim T_{S_u,\bQ} = 3n$. After a finite extension of $\kappa(u)$, choose a lift of the point $u\to\mathrm{Sh}$ to the Hodge-type Shimura curve, and let $A_u$ be the associated abelian variety of \S\ref{sec:ShimuraDatum}. Up to isogeny, $A_u$ is the Kuga--Satake abelian variety of $T_{S_u,\bQ}$. 
Consequently, with the full Clifford algebra convention, the Kuga--Satake abelian variety $\operatorname{KS}(S_u,h)$ associated with $S_u$ is isogenous to $A_u^{2^{21-3n}}$ over a finite extension of $\kappa(u)$; compare \cite{MR3586372}*{Example~4.2.4}. 
By \Cref{thm:main}, $A_u$, and hence $\operatorname{KS}(S_u,h)$, has supersingular reduction at infinitely many primes. 

At all but finitely many finite places $v$ of a common finite extension of $\kappa(u)$, the integral Kuga--Satake construction and its crystalline comparison give a Frobenius-equivariant embedding
\[
 H^2\cris(S_{u,v}/W(k_v))_{\mathrm{prim}}(1)[1/p]
 \hookrightarrow
 \operatorname{End}_{W(k_v)[1/p]}
 \bigl(
 H^1\cris(\operatorname{KS}(S_u,h)_v/W(k_v))[1/p]
 \bigr),
\]
where $p$ is the residue characteristic; see \cite{MR3370622}*{Proposition~5.7, Corollary~5.14, and Theorem~5.17(3)}. At a supersingular prime $v$ of the Kuga--Satake abelian variety $\operatorname{KS}(S_u,h)$, the K3 surface $S_{u,v}$ is supersingular, and $\rho(S_{u,\overline{k_v}})=22$ by the Tate conjecture \cite{MR3370622}*{Theorem~1}. 

The same argument applies when $n=7$, provided that $T$ embeds into $\Lambda_{\mathrm{K3},\bQ}$. In that case its orthogonal complement must be $\langle\operatorname{disc}(F)\rangle$, so the required condition is
\[
 T\perp\langle\disc(F)\rangle
 \simeq \Lambda_{\mathrm{K3},\bQ}.
\]

\bibliographystyle{amsalpha}
\bibliography{references}

@article {MR2414789,
    AUTHOR = {Baba, Srinath and Granath, H{\aa}kan},
     TITLE = {Primes of superspecial reduction for {QM} abelian surfaces},
   JOURNAL = {Bull. Lond. Math. Soc.},
  FJOURNAL = {Bulletin of the London Mathematical Society},
    VOLUME = {40},
      YEAR = {2008},
    NUMBER = {2},
     PAGES = {311--318},
      ISSN = {0024-6093,1469-2120},
   MRCLASS = {11G18 (11G15 11G25 14G35)},
  MRNUMBER = {2414789},
MRREVIEWER = {Adrian\ Vasiu},
       DOI = {10.1112/blms/bdn008},
       URL = {https://doi.org/10.1112/blms/bdn008},
}

@article {MR1657992,
    AUTHOR = {DiPippo, Stephen A. and Howe, Everett W.},
     TITLE = {Real polynomials with all roots on the unit circle and abelian
              varieties over finite fields},
   JOURNAL = {J. Number Theory},
  FJOURNAL = {Journal of Number Theory},
    VOLUME = {73},
      YEAR = {1998},
    NUMBER = {2},
     PAGES = {426--450},
      ISSN = {0022-314X,1096-1658},
   MRCLASS = {11G25 (11C08 12D10 14G15 14K02)},
  MRNUMBER = {1657992},
MRREVIEWER = {Dino\ J.\ Lorenzini},
       DOI = {10.1006/jnth.1998.2302},
       URL = {https://doi.org/10.1006/jnth.1998.2302},
}

@article {MR2492400,
    AUTHOR = {van Geemen, Bert},
     TITLE = {Real multiplication on {K3} surfaces and {K}uga-{S}atake
              varieties},
   JOURNAL = {Michigan Math. J.},
  FJOURNAL = {Michigan Mathematical Journal},
    VOLUME = {56},
      YEAR = {2008},
    NUMBER = {2},
     PAGES = {375--399},
      ISSN = {0026-2285,1945-2365},
   MRCLASS = {14J28 (11G15 14C30)},
  MRNUMBER = {2492400},
MRREVIEWER = {Trygve\ Johnsen},
       DOI = {10.1307/mmj/1224783519},
       URL = {https://doi.org/10.1307/mmj/1224783519},
}

@article {MR903384,
    AUTHOR = {Elkies, Noam D.},
     TITLE = {The existence of infinitely many supersingular primes for
              every elliptic curve over {${\bf Q}$}},
   JOURNAL = {Invent. Math.},
  FJOURNAL = {Inventiones Mathematicae},
    VOLUME = {89},
      YEAR = {1987},
    NUMBER = {3},
     PAGES = {561--567},
      ISSN = {0020-9910,1432-1297},
   MRCLASS = {11G05 (14G25)},
  MRNUMBER = {903384},
MRREVIEWER = {David\ Grant},
       DOI = {10.1007/BF01388985},
       URL = {https://doi.org/10.1007/BF01388985},
}

@article {MR1030140,
    AUTHOR = {Elkies, Noam D.},
     TITLE = {Supersingular primes for elliptic curves over real number
              fields},
   JOURNAL = {Compositio Math.},
  FJOURNAL = {Compositio Mathematica},
    VOLUME = {72},
      YEAR = {1989},
    NUMBER = {2},
     PAGES = {165--172},
      ISSN = {0010-437X,1570-5846},
   MRCLASS = {11G05},
  MRNUMBER = {1030140},
MRREVIEWER = {Joseph\ H.\ Silverman},
       URL = {http://www.numdam.org/item?id=CM_1989__72_2_165_0},
}

@incollection {MR1144318,
    AUTHOR = {Elkies, Noam D.},
     TITLE = {Distribution of supersingular primes},
      NOTE = {Journ\'ees Arithm\'etiques, 1989 (Luminy, 1989)},
   JOURNAL = {Ast\'erisque},
  FJOURNAL = {Ast\'erisque},
    NUMBER = {198-200},
      YEAR = {1991},
     PAGES = {127--132},
      ISSN = {0303-1179,2492-5926},
   MRCLASS = {11G05},
  MRNUMBER = {1144318},
MRREVIEWER = {Joseph\ H.\ Silverman},
}

@book {MR2061214,
    AUTHOR = {Iwaniec, Henryk and Kowalski, Emmanuel},
     TITLE = {Analytic number theory},
    SERIES = {American Mathematical Society Colloquium Publications},
    VOLUME = {53},
 PUBLISHER = {American Mathematical Society, Providence, RI},
      YEAR = {2004},
     PAGES = {xii+615},
      ISBN = {0-8218-3633-1},
   MRCLASS = {11-02 (11Fxx 11Lxx 11Mxx 11Nxx)},
  MRNUMBER = {2061214},
MRREVIEWER = {K.\ Soundararajan},
       DOI = {10.1090/coll/053},
       URL = {https://doi.org/10.1090/coll/053},
}

@article {MR2669706,
    AUTHOR = {Kisin, Mark},
     TITLE = {Integral models for {S}himura varieties of abelian type},
   JOURNAL = {J. Amer. Math. Soc.},
  FJOURNAL = {Journal of the American Mathematical Society},
    VOLUME = {23},
      YEAR = {2010},
    NUMBER = {4},
     PAGES = {967--1012},
      ISSN = {0894-0347,1088-6834},
   MRCLASS = {11G18 (14G35)},
  MRNUMBER = {2669706},
MRREVIEWER = {Jeffrey\ D.\ Achter},
       DOI = {10.1090/S0894-0347-10-00667-3},
       URL = {https://doi.org/10.1090/S0894-0347-10-00667-3},
}

@book {MR1282723,
    AUTHOR = {Lang, Serge},
     TITLE = {Algebraic number theory},
    SERIES = {Graduate Texts in Mathematics},
    VOLUME = {110},
   EDITION = {Second},
 PUBLISHER = {Springer-Verlag, New York},
      YEAR = {1994},
     PAGES = {xiv+357},
      ISBN = {0-387-94225-4},
   MRCLASS = {11Rxx (11-01 11-02)},
  MRNUMBER = {1282723},
MRREVIEWER = {M.\ Ram\ Murty},
       DOI = {10.1007/978-1-4612-0853-2},
       URL = {https://doi.org/10.1007/978-1-4612-0853-2},
}

@article {MR3484114,
    AUTHOR = {Madapusi Pera, Keerthi},
     TITLE = {Integral canonical models for spin {S}himura varieties},
   JOURNAL = {Compos. Math.},
  FJOURNAL = {Compositio Mathematica},
    VOLUME = {152},
      YEAR = {2016},
    NUMBER = {4},
     PAGES = {769--824},
      ISSN = {0010-437X,1570-5846},
   MRCLASS = {11G18 (14G35)},
  MRNUMBER = {3484114},
MRREVIEWER = {Shuichiro\ Takeda},
       DOI = {10.1112/S0010437X1500740X},
       URL = {https://doi.org/10.1112/S0010437X1500740X},
}

@article {MR3370622,
    AUTHOR = {Madapusi Pera, Keerthi},
     TITLE = {The {T}ate conjecture for {K}3 surfaces in odd characteristic},
   JOURNAL = {Invent. Math.},
  FJOURNAL = {Inventiones Mathematicae},
    VOLUME = {201},
      YEAR = {2015},
    NUMBER = {2},
     PAGES = {625--668},
      ISSN = {0020-9910,1432-1297},
   MRCLASS = {14J28 (11G10 14G17 14G35 14K15)},
  MRNUMBER = {3370622},
MRREVIEWER = {G.\ K.\ Sankaran},
       DOI = {10.1007/s00222-014-0557-5},
       URL = {https://doi.org/10.1007/s00222-014-0557-5},
}

@book {MR654325,
    AUTHOR = {Deligne, Pierre and Milne, James S. and Ogus, Arthur and Shih,
              Kuang-yen},
     TITLE = {Hodge cycles, motives, and {S}himura varieties},
    SERIES = {Lecture Notes in Mathematics},
    VOLUME = {900},
 PUBLISHER = {Springer-Verlag, Berlin-New York},
      YEAR = {1982},
     PAGES = {ii+414},
      ISBN = {3-540-11174-3},
   MRCLASS = {14Kxx (10D25 12A67 14A20 14F30 14K22)},
  MRNUMBER = {654325},
}

@book {MR3586372,
    AUTHOR = {Huybrechts, Daniel},
     TITLE = {Lectures on {K}3 surfaces},
    SERIES = {Cambridge Studies in Advanced Mathematics},
    VOLUME = {158},
 PUBLISHER = {Cambridge University Press, Cambridge},
      YEAR = {2016},
     PAGES = {xi+485},
      ISBN = {978-1-107-15304-2},
   MRCLASS = {14J28},
  MRNUMBER = {3586372},
MRREVIEWER = {Shigeyuki\ Kondo},
       DOI = {10.1017/CBO9781316594193},
       URL = {https://doi.org/10.1017/CBO9781316594193},
}

@book {MR772569,
    AUTHOR = {Katz, Nicholas M. and Mazur, Barry},
     TITLE = {Arithmetic moduli of elliptic curves},
    SERIES = {Annals of Mathematics Studies},
    VOLUME = {108},
 PUBLISHER = {Princeton University Press, Princeton, NJ},
      YEAR = {1985},
     PAGES = {xiv+514},
      ISBN = {0-691-08349-5; 0-691-08352-5},
   MRCLASS = {11G05 (11F11 14G25 14K15)},
  MRNUMBER = {772569},
MRREVIEWER = {Kenneth\ A.\ Ribet},
       DOI = {10.1515/9781400881710},
       URL = {https://doi.org/10.1515/9781400881710},
}

@article {MR1485921,
    AUTHOR = {Kottwitz, Robert E.},
     TITLE = {Isocrystals with additional structure. {II}},
   JOURNAL = {Compositio Math.},
  FJOURNAL = {Compositio Mathematica},
    VOLUME = {109},
      YEAR = {1997},
    NUMBER = {3},
     PAGES = {255--339},
      ISSN = {0010-437X,1570-5846},
   MRCLASS = {20G25 (11S25 14F30 14L05)},
  MRNUMBER = {1485921},
MRREVIEWER = {Guy\ Rousseau},
       DOI = {10.1023/A:1000102604688},
       URL = {https://doi.org/10.1023/A:1000102604688},
}

@article {MR2252119,
    AUTHOR = {Kottwitz, Robert E.},
     TITLE = {Dimensions of {N}ewton strata in the adjoint quotient of
              reductive groups},
   JOURNAL = {Pure Appl. Math. Q.},
  FJOURNAL = {Pure and Applied Mathematics Quarterly},
    VOLUME = {2},
      YEAR = {2006},
    NUMBER = {3},
     PAGES = {817--836},
      ISSN = {1558-8599,1558-8602},
   MRCLASS = {14G35 (11G18 14L05 20G25)},
  MRNUMBER = {2252119},
MRREVIEWER = {Eva\ Viehmann},
       DOI = {10.4310/PAMQ.2006.v2.n3.a10},
       URL = {https://doi.org/10.4310/PAMQ.2006.v2.n3.a10},
}

@book {MR568299,
    AUTHOR = {Lang, Serge and Trotter, Hale},
     TITLE = {Frobenius distributions in {${\rm GL}\sb{2}$}-extensions},
    SERIES = {Lecture Notes in Mathematics},
    VOLUME = {504},
      NOTE = {Distribution of Frobenius automorphisms in ${\rm
              GL}\sb{2}$-extensions of the rational numbers},
 PUBLISHER = {Springer-Verlag, Berlin-New York},
      YEAR = {1976},
     PAGES = {iii+274},
   MRCLASS = {12A50 (10K05)},
  MRNUMBER = {568299},
MRREVIEWER = {G.\ Frey},
}

@article {MR1129315,
    AUTHOR = {Lenstra, Jr., H. W.},
     TITLE = {Algorithms in algebraic number theory},
   JOURNAL = {Bull. Amer. Math. Soc. (N.S.)},
  FJOURNAL = {American Mathematical Society. Bulletin. New Series},
    VOLUME = {26},
      YEAR = {1992},
    NUMBER = {2},
     PAGES = {211--244},
      ISSN = {0273-0979,1088-9485},
   MRCLASS = {11Y40 (11R27 11R29)},
  MRNUMBER = {1129315},
MRREVIEWER = {Ren\'e\ Schoof},
       DOI = {10.1090/S0273-0979-1992-00284-7},
       URL = {https://doi.org/10.1090/S0273-0979-1992-00284-7},
}

@article {MR2666906,
    AUTHOR = {Milne, James S. and Suh, Junecue},
     TITLE = {Nonhomeomorphic conjugates of connected {S}himura varieties},
   JOURNAL = {Amer. J. Math.},
  FJOURNAL = {American Journal of Mathematics},
    VOLUME = {132},
      YEAR = {2010},
    NUMBER = {3},
     PAGES = {731--750},
      ISSN = {0002-9327,1080-6377},
   MRCLASS = {14G35 (11G18)},
  MRNUMBER = {2666906},
       DOI = {10.1353/ajm.0.0112},
       URL = {https://doi.org/10.1353/ajm.0.0112},
}

@article {MR2774304,
    AUTHOR = {Rizov, Jordan},
     TITLE = {Kuga-{S}atake abelian varieties of {K}3 surfaces in mixed
              characteristic},
   JOURNAL = {J. Reine Angew. Math.},
  FJOURNAL = {Journal f\"ur die Reine und Angewandte Mathematik. [Crelle's
              Journal]},
    VOLUME = {648},
      YEAR = {2010},
     PAGES = {13--67},
      ISSN = {0075-4102,1435-5345},
   MRCLASS = {14K10 (14D22 14G35 14J10 14J28)},
  MRNUMBER = {2774304},
MRREVIEWER = {Lars\ Halvard\ Halle},
       DOI = {10.1515/CRELLE.2010.078},
       URL = {https://doi.org/10.1515/CRELLE.2010.078},
}

@book {MR2705896,
    AUTHOR = {Sadykov, Marat},
     TITLE = {Two results in the arithmetic of {S}himura curves},
      NOTE = {Thesis (Ph.D.)--Columbia University},
 PUBLISHER = {ProQuest LLC, Ann Arbor, MI},
      YEAR = {2004},
     PAGES = {61},
      ISBN = {978-0496-76283-5},
   MRCLASS = {99-05},
  MRNUMBER = {2705896},
       URL =
              {http://gateway.proquest.com/openurl?url_ver=Z39.88-2004&rft_val_fmt=info:ofi/fmt:kev:mtx:dissertation&res_dat=xri:pqdiss&rft_dat=xri:pqdiss:3129023},
}

@article {MR3841493,
    AUTHOR = {Shankar, Ananth N. and Tsimerman, Jacob},
     TITLE = {Unlikely intersections in finite characteristic},
   JOURNAL = {Forum Math. Sigma},
  FJOURNAL = {Forum of Mathematics. Sigma},
    VOLUME = {6},
      YEAR = {2018},
     PAGES = {Paper No. e13, 17},
      ISSN = {2050-5094},
   MRCLASS = {11G20 (14G35)},
  MRNUMBER = {3841493},
MRREVIEWER = {Takehiro\ Hasegawa},
       DOI = {10.1017/fms.2018.15},
       URL = {https://doi.org/10.1017/fms.2018.15},
}

@article {MR4557079,
    AUTHOR = {Shen, Xu and Zhang, Chao},
     TITLE = {Stratifications in good reductions of {S}himura varieties of
              abelian type},
   JOURNAL = {Asian J. Math.},
  FJOURNAL = {Asian Journal of Mathematics},
    VOLUME = {26},
      YEAR = {2022},
    NUMBER = {2},
     PAGES = {167--226},
      ISSN = {1093-6106,1945-0036},
   MRCLASS = {14G35 (11G18)},
  MRNUMBER = {4557079},
MRREVIEWER = {Yifan\ Yang},
       DOI = {10.4310/ajm.2022.v26.n2.a2},
       URL = {https://doi.org/10.4310/ajm.2022.v26.n2.a2},
}

@article {MR572971,
    AUTHOR = {Shimura, Goro},
     TITLE = {On the real points of an arithmetic quotient of a bounded
              symmetric domain},
   JOURNAL = {Math. Ann.},
  FJOURNAL = {Mathematische Annalen},
    VOLUME = {215},
      YEAR = {1975},
     PAGES = {135--164},
      ISSN = {0025-5831,1432-1807},
   MRCLASS = {14G20 (10D10 32N05)},
  MRNUMBER = {572971},
       DOI = {10.1007/BF01432692},
       URL = {https://doi.org/10.1007/BF01432692},
}

@article {MR3744855,
    AUTHOR = {Tsimerman, Jacob},
     TITLE = {The {A}ndr\'e-{O}ort conjecture for {$\mathcal A_g$}},
   JOURNAL = {Ann. of Math. (2)},
  FJOURNAL = {Annals of Mathematics. Second Series},
    VOLUME = {187},
      YEAR = {2018},
    NUMBER = {2},
     PAGES = {379--390},
      ISSN = {0003-486X,1939-8980},
   MRCLASS = {11G15 (11G18 14G35)},
  MRNUMBER = {3744855},
MRREVIEWER = {Patrick\ Morton},
       DOI = {10.4007/annals.2018.187.2.2},
       URL = {https://doi.org/10.4007/annals.2018.187.2.2},
}

@article {MR3744857,
    AUTHOR = {Yuan, Xinyi and Zhang, Shou-Wu},
     TITLE = {On the averaged {C}olmez conjecture},
   JOURNAL = {Ann. of Math. (2)},
  FJOURNAL = {Annals of Mathematics. Second Series},
    VOLUME = {187},
      YEAR = {2018},
    NUMBER = {2},
     PAGES = {533--638},
      ISSN = {0003-486X,1939-8980},
   MRCLASS = {11G15 (14G10 14G40)},
  MRNUMBER = {3744857},
MRREVIEWER = {Dipendra\ Prasad},
       DOI = {10.4007/annals.2018.187.2.4},
       URL = {https://doi.org/10.4007/annals.2018.187.2.4},
}

@misc{hui2025distributionsupersingularprimesabelian,
      title={On distribution of supersingular primes of abelian varieties and {K3} surfaces}, 
      author={Chun-Yin Hui},
      year={2025},
      eprint={2504.08088},
      archivePrefix={arXiv},
      primaryClass={math.NT},
      url={https://arxiv.org/abs/2504.08088}, 
}

@misc{LMPT,
      title={Infinitely many primes of basic reduction for some abelian fourfolds}, 
      author={Wanlin Li and Elena Mantovan and Rachel Pries and Yunqing Tang},
      year={2025},
      eprint={2511.05322},
      archivePrefix={arXiv},
      primaryClass={math.NT},
      url={https://arxiv.org/abs/2511.05322}, 
}

@misc{chen2025infinitelysupersingularprimesmumfords,
      title={Infinitely many supersingular primes for some {M}umford's abelian fourfolds}, 
      author={Fangu Chen},
      year={2025},
      eprint={2511.06654},
      archivePrefix={arXiv},
      primaryClass={math.NT},
      url={https://arxiv.org/abs/2511.06654}, 
}

@misc{bayerfluckiger2026k3surfacesrealcomplex,
      title={{K3} surfaces with real or complex multiplication}, 
      author={Eva Bayer-Fluckiger and Bert van Geemen and Matthias Schütt},
      year={2026},
      eprint={2401.04072},
      archivePrefix={arXiv},
      primaryClass={math.AG},
      url={https://arxiv.org/abs/2401.04072}, 
}

\end{document}